\documentclass[10pt]{amsart}
\RequirePackage[a4paper, includehead, headheight=0.6cm, inner=2.0cm ,outer=2.0cm, top=2.5cm, bottom=2.5cm]{geometry}
\usepackage[utf8]{inputenc}
\usepackage{amsmath, amssymb, amsthm, mathtools}
\numberwithin{equation}{section}%
\usepackage[hidelinks]{hyperref}
\usepackage{geometry}
\usepackage{enumitem}
\usepackage{graphicx}
\usepackage[numbers]{natbib}
\usepackage{setspace}
\usepackage{xcolor}
\usepackage{mathrsfs}
\usepackage{pgfplots}%
\pgfplotsset{width=6cm,compat=1.18}
\usepackage{tikz}
\usepackage{float}%
\usepackage{booktabs}%
\usepackage{array}

\title[Control and Mean Field Games for Volterra Equations]{Optimal control and mean field games in weak formulation for stochastic Volterra equations}

\newcommand{\real}{\mathbb{R}}%
\newcommand{\Nat}{\mathbb{N}}%
\newcommand{\E}{\mathbb{E}}%
\newcommand{\Prob}{\mathbb{P}}%
\newcommand{\eps}{\varepsilon}%
\newcommand{\norm}[1]{\lVert #1 \rVert}%
\newcommand{\C}{\mathcal{C}}

\theoremstyle{plain}
\newtheorem{theorem}{Theorem}[section]
\newtheorem{lemma}[theorem]{Lemma}
\newtheorem{proposition}[theorem]{Proposition}

\theoremstyle{definition}
\newtheorem{definition}[theorem]{Definition}
\newtheorem{example}[theorem]{Example}
\theoremstyle{remark}
\newtheorem{remark}[theorem]{Remark}

\newlength{\hyplabelwidth}
\newlist{hypotheses}{itemize}{1}
\setlist[hypotheses]{labelwidth=\hyplabelwidth, labelsep=0.6em, leftmargin=!, align=left,
  topsep=0.5\baselineskip, itemsep=0.3\baselineskip, parsep=0pt}
\makeatletter
\newcommand{\hypitem}[2][]{%
  \item[\textbf{(#2)}]\phantomsection
  \protected@edef\@currentlabel{(#2)}\label{hyp:#2}%
  \if\relax\detokenize{#1}\relax\else\textit{#1.}\ \fi}
\makeatother
\newcommand{\hyp}[1]{\ref{hyp:#1}}

\author{Niccolò Fontana}
\address{Politecnico di Milano, Dipartimento di Matematica}
\email{niccolo.fontana@polimi.it}
\date{}

\begin{document}

\begin{abstract}
We consider a stochastic optimal control problem in weak formulation for stochastic Volterra equations (SVEs), with kernels that may be singular and need not be of convolution type. Working directly on the original finite-dimensional dynamics, without any Markovian lifting, we represent the value process of the problem through the solution to a suitable backward stochastic differential equation (BSDE) whose driver is given by the Hamiltonian, and we characterize optimal controls as measurable maximizers of the Hamiltonian. We then extend this approach to mean field games (MFGs) for SVEs, building on the weak formulation of Carmona and Lacker, which we adapt to state processes that are neither Markovian nor semimartingales: a fixed point argument over the population's law, combined with the same BSDE representation, yields the existence of a solution of the MFG, its uniqueness under a monotonicity condition, and an approximate Nash equilibrium in distributed strategies for the associated $N$-player game, with an explicit rate of order $1/\sqrt N$ when the dependence on the population is Lipschitz through a moment. As an application of this methodology, we treat two relevant examples that exhibit the characteristic memory effects captured by Volterra equations: an advertising model in which a company invests to increase product goodwill and which we later extend to a continuum of firms competing with each other, and an optimal execution problem in which an agent liquidates a position under transient price impact.

\end{abstract}

\maketitle

\section{Introduction}
\noindent In this work, we address a stochastic optimal control problem in weak formulation for stochastic Volterra equations (SVEs) of the form
$$
X_t = x + \int_0^t K(s,t)b(s,X_s)ds + \int_0^t K(s,t)\sigma(s,X_s)dW_s,
$$
where $W$ is a $d$-dimensional Brownian motion, $b$ and $\sigma$ are the drift and the diffusion and $K$ is a deterministic matrix kernel. Since the seminal works of Berger and Mizel \cite{Berger_mizel_Volterra_first,Berger_mizel_Volterra_second}, SVEs have attracted a lot of attention due to their capability to reproduce rough behaviour and to incorporate memory or delay effects. Such features are essential in a wide range of applications, including population dynamics, energy finance and volatility modeling. Unfortunately, this comes with some drawbacks. It is a well-known fact that solutions to SVEs are neither Markov processes (excluding the simple case of exponential kernels $K(s,t)=e^{-\beta(t-s)}$) nor semimartingales if the kernel is singular, namely when $\lim_{s\to t}K(s,t)=\infty$. These are quite relevant issues when studying optimal control problems, as many of the classical resolution methods (such as the Dynamic Programming Principle and the associated Hamilton-Jacobi-Bellman equation) rely on the Markovianity of the state process. A large body of the recent literature has addressed this difficulty by recovering the Markov property through infinite-dimensional lifting procedures, whereby the original Volterra equation is embedded into a suitably chosen Banach or Hilbert space. While this strategy has proved remarkably successful, it inevitably increases the analytical complexity of the problem and often requires structural assumptions on the kernel. The purpose of the present paper is to show that, for a broad class of stochastic Volterra equations, such a lifting procedure can be avoided altogether.

\medskip
\noindent \textbf{Control problem.} Motivated by the classical Markovian setting, we work directly with the original finite-dimensional non-Markovian dynamics by exploiting the weak formulation of stochastic optimal control (where the admissible control is not only a progressive process, as opposed to the strong formulation, but rather a probability space) together with a probabilistic characterization of the value of the problem through backward stochastic differential equations (BSDE). More precisely, rather than adding the control directly into the dynamics, we introduce the control process through a change of measure à la Girsanov with a bounded function $r(t,x,a)$. In particular, given a progressive process $\alpha$, we define a new probability measure through an exponential martingale
\begin{equation*}
    \begin{aligned}
        L^\alpha_t & = \exp\left\{ \int_0^t r(s,X_s,\alpha_s)dW_s - \frac{1}{2}\int_0^t |r(s,X_s,\alpha_s)|^2ds \right\}, \\[0.02cm]
    \rm{d}\Prob^\alpha & = L_T^\alpha\, \rm{d}\Prob,
    \end{aligned}
\end{equation*}
and change the dynamics of the SVEs to
$$
X_t = x + \int_0^t K(s,t)[b(s,X_s)+\sigma(s,X_s)r(s,X_s,\alpha_s)]ds + \int_0^t K(s,t)\sigma(s,X_s)dW_s^\alpha
$$
thanks to the introduction of a new $\Prob^\alpha$-Brownian motion $W^\alpha_t = W_t - \int_0^t r(s,X_s,\alpha_s)ds$. We then consider the optimization problem
\begin{align*}
    J(\alpha)  = \E^\alpha\left[ \int_0^T f(s,X_s,\alpha_s)ds + g(X_T) \right], \qquad v_0 = \sup_{\alpha}J(\alpha),
\end{align*}
where $\E^\alpha$ is the expectation under $\Prob^\alpha$. To solve such a problem, we rely on a probabilistic representation of the value of the control problem. In particular, we define the Hamiltonian function as the supremum over all constant controls of the running gain $f$ plus the function $r$, more precisely
$$
H(t,x,z) = \sup_{a \in A} [ f(t,x,a) + z\cdot r(t,x,a) ], \quad t \in [0,T], x \in \real^n, z \in \real^d,
$$
where $A$ is the space where the controls take values. This naturally leads to a BSDE whose driver is given by the Hamiltonian evaluated in the state process $X$
$$
\begin{dcases}
        -dY_t = H(t,X_t,Z_t)dt - Z_t dW_t, \quad t \in [0,T] \\
        Y_T = g(X_T).
    \end{dcases}
$$
We prove that the (deterministic) initial value $Y_0$ coincides with the value of the stochastic control problem $v_0$ and that any measurable maximizer of the Hamiltonian yields an optimal control. This provides a complete probabilistic characterization of the optimal control problem while remaining entirely on the original non-Markovian Volterra dynamics, without introducing any infinite-dimensional state variable.

\medskip
\noindent\textbf{Mean field games.} The above scheme extends naturally to a game-theoretic setting, which we now motivate informally. Consider a population of $N$ statistically identical agents, indexed by $i=1,\dots,N$, each holding a private state process $X^i$ solving an SVE of the form
$$
X^i_t = x + \int_0^t K(s,t)[b(s,X^i_s)+\sigma(s,X^i_s)r(s,X^i_s,\mu^N,\alpha^i_s)]ds + \int_0^t K(s,t)\sigma(s,X^i_s)dW^i_s,
$$
where $\alpha^i$ is the control of player $i$, $W^i$ are $N$ independent Brownian motions and $\mu^N$ is the empirical measure of the states
$$
\mu^N := \frac{1}{N}\sum_{j=1}^N \delta_{X^j}.
$$
All the players share the same drift, diffusion coefficients and kernel. Suppose that agent $i$'s payoff is coupled to the other agents only through $\mu^N$, that is
$$
\E\left[ \int_0^T f(s,X^i_s,\mu^N,\alpha^i_s)ds + g(X^i_T,\mu^N) \right].
$$
When $N$ is large, by the symmetry of the model, a single agent's own contribution to $\mu^N$ is negligible, and it is natural for her to treat $\mu^N$ as a fixed law $\mu$. This heuristic, independently developed by Lasry and Lions \cite{LasryLions2006,LasryLions2006II,LasryLions2007} and by Huang, Caines, and Malhamé \cite{HuangCainesMalhame2003,HuangCainesMalhame2006,
HuangCainesMalhame2007_2} leads to the mean field game problem, which for our weak-formulation approach to SVEs takes the following form:
\begin{enumerate}
    \item[(1)] fix a probability measure $\mu \in \mathcal P(\mathcal C)$ on path space, standing for a candidate law of the population;
    \item[(2)] with $\mu$ frozen, solve the resulting optimal control problem in weak formulation:
    $$
    \begin{dcases}
        X_t = x + \int_0^t K(s,t)[b(s,X_s)+\sigma(s,X_s)r(s,X_s,\mu,\alpha_s)]ds + \int_0^t K(s,t)\sigma(s,X_s)dW_s, \\
        v_0^\mu = \sup_{\alpha \in \mathcal A} \E\left[ \int_0^T f(s,X_s,\mu,\alpha_s)ds + g(X_T,\mu) \right];
    \end{dcases}
    $$
    \item[(3)] find an optimal control $\widehat\alpha^\mu$ for this problem, inject it into the dynamics of $X$, and let $\phi(\mu,\widehat\alpha^\mu)$ denote the law of the resulting state process;
    \item[(4)] find a fixed point $\mu = \phi(\mu,\widehat\alpha^\mu)$.
\end{enumerate}
Steps (2)--(3) are carried out by exactly the same recipe described above: a Hamiltonian $H(t,x,\mu,z)$ and a BSDE
$$
\begin{dcases}
        -dY^\mu_t = H(t,X_t,\mu,Z_t^\mu)dt - Z_t^\mu dW_t, \quad t \in [0,T] \\
        Y_T^\mu = g(X_T,\mu)
    \end{dcases}
$$
and the corresponding maximizer $\widehat\alpha(t,X_t,\mu,Z_t^\mu)$ of the Hamiltonian is the best response to $\mu$; a mean field game (MFG) solution is then a population law $\mu$ that is consistent with this procedure, i.e.\ a fixed point of the map sending a candidate population law to the law generated by the corresponding best response, as in step (4) above. Following Carmona and Lacker \cite{Carmona_Lacker}, we obtain such a fixed point via a Kakutani-type argument, and its uniqueness under a monotonicity condition of Lasry--Lions type. Starting from a solution of the MFG, we then construct strategies for the $N$-player game in which each player only uses her own noise, and we show that they form an approximate Nash equilibrium, in the sense that no player can improve her payoff by more than a quantity $\eps_N \to 0$ through unilateral deviation, even when deviations may depend on the noises of all the players. When the dependence on the population is Lipschitz through a moment, we also obtain the explicit rate $\eps_N\le C/\sqrt N$. While our proofs follow the strategy of \cite{Carmona_Lacker}, carrying it over to SVEs requires several new ingredients and, to the best of our knowledge, yields the first existence, uniqueness and approximation results for MFGs driven by SVEs beyond the linear-quadratic setting. First, the state process is in general neither a Markov process nor a semimartingale, since the kernel may be singular; moreover, the diffusion coefficient need not be invertible, whereas \cite{Carmona_Lacker} work with It\^o processes driven by a nondegenerate volatility. We show that their fixed point argument only relies on two structural properties of the state equation, which hold for SVEs under the change of measure described above. Second, we formulate the continuity requirements in the measure argument with respect to the Wasserstein distance $\mathcal W_1$, which covers the interactions arising in applications and is easy to check in practice, and we show that all the topologies involved coincide on the set in which the fixed point is sought. Third, since a Volterra process does not in general generate the filtration of its driving noise, the closed-loop construction of the $N$-player game of \cite{Carmona_Lacker} is not available; we replace it with a construction on the reference probability space, in which each player's equilibrium strategy is a functional of her own noise, and which also simplifies the optimality step of the approximation argument. Finally, we apply these results to a competitive advertising model with carryover effects, in which the best response depends on the distribution of the competitors through a multiplicative interaction, and we obtain a unique equilibrium together with an approximate Nash equilibrium for the game with $N$ firms, with rate $C/\sqrt N$.

\medskip
\noindent\textbf{Related literature.} Our work is closely related to the growing literature on optimal control for stochastic Volterra equations, where the main challenge consists in overcoming the lack of the Markov property. Most existing approaches tackle this issue by recovering Markovianity through an infinite-dimensional lifting of the original dynamics, although the analytical techniques and the class of admissible kernels vary considerably. Remarkable contributions in this direction include the lifting procedures developed in \cite{Pham_volterra_LQ, DiNunno_giordano_lifting, hamaguchi, Possamai_Talbi_contract, Viens_Zhang_lifting}. Among the papers addressing optimal control through this philosophy, Di Nunno and Giordano \cite{DiNunno_giordano_lifting} consider, similarly to us, a dynamics satisfying the ``structure condition'' (namely, the drift is of the form $b(t,x)+\sigma(t,x) r(t,x,a)$ and the diffusion is uncontrolled), lifted through a semigroup-type representation of the kernel (which restricts the admissible kernels) on a UMD Banach space, and characterize the value function of the lifted problem as the mild solution to an HJB equation. They obtain their result through BSDEs on the lifted space driven by the Hamiltonian, in the same spirit of our work. Possamaï and Talbi \cite{Possamai_Talbi_contract} generalize this lifting to kernels that need not be of convolution type, by lifting into a Sobolev space and using the theory of viscosity solutions on Hilbert spaces; notably, in the special case of uncontrolled volatility they too obtain, on the lifted state, a Hamiltonian/BSDE representation structurally close to ours. Their approach, however, explicitly excludes singular kernels, a point they discuss at length in their Section 7, showing that the obstruction is not merely one of probabilistic well-posedness but is intrinsic to the Sobolev-space lifting itself. A different philosophy, closer in spirit to the present work of not appealing to Markovian lifts, is contained in the work by Cárdenas, Pulido and Serrano \cite{Cardenas_Pulido_Serrano}. They establish the existence of optimal controls for SVEs of convolution type, in a relaxed formulation: a formulation weaker than ours in which admissible controls are probability measures on the control set rather than strict $A$-valued processes. Unlike us, they allow the control to enter the diffusion coefficient as well, but, on the other hand, their kernel is required to be of convolution type and their existence result does not come with an explicit characterization of the optimal control.

Relative to this literature, our contribution is to dismiss the lift altogether: working with the weak formulation, we obtain a BSDE representation of the value of the control problem directly on the original, finite-dimensional SVE, for kernels that may be singular on the diagonal and need not be of convolution type. In fact, our approach requires no assumption on the kernel beyond those ensuring that the uncontrolled SVE is well-posed. Working on the original SVE also yields two practical advantages, illustrated by the applications on advertising and optimal execution: the optimal control is obtained explicitly, as a measurable maximizer of a finite-dimensional Hamiltonian, and numerical simulation is comparatively straightforward, since the SVE under the reference probability $\Prob$ is uncontrolled, so that $X$ can be simulated once and the BSDE solved on top of it, rather than jointly with a possibly infinite-dimensional controlled dynamics.

\smallskip
Mean field games for SVEs have so far been studied in the linear-quadratic (LQ) case. Huang, Li and Wang \cite{Huang_Li_Wang} were the first to consider a large-population LQ game whose representative state follows a stochastic Volterra equation; their kernels are bounded, excluding singular ones, and the noise is additive. Abi~Jaber, Neuman and Voß \cite{AJ_Neuman_Vos} treat stochastic Volterra LQ games as a particular instance of a general class of $N$-player LQ games with $L^2$-operator costs, and obtain the Nash equilibria of the $N$-player game and of its mean field limit semi-explicitly, in terms of operator resolvents, allowing for singular kernels as well as for common noise; their approach requires the noise to enter as an exogenous input, so that neither the state nor the control acts on the diffusion coefficient \cite[Section~3.1 and Remark~3.2]{AJ_Neuman_Vos}.
In \cite{LQ_Volterra_MFG}, LQ mean field games for SVEs of convolution type with completely monotone, possibly singular kernels are studied through a Markovian lifting, in the case where the state, the population mean and the control enter the diffusion coefficient.
We do not obtain explicit equilibria, but we allow for nonlinear coefficients, non-quadratic gains, mean field interactions both in the drift and in the gains, and a state-dependent diffusion coefficient, with singular and non-convolution kernels, and we establish existence, uniqueness and approximate Nash equilibria by a fixed point argument in the weak formulation. On the other hand, the weak formulation requires the control and the population to act on the drift through the function $r$, with an uncontrolled diffusion coefficient and a compact control set, and we do not consider common noise.

\smallskip
\noindent\textbf{Outline of the paper.} The paper is organized as follows. In Section \ref{sec:2}, we explain the formulation of the problem. We introduce SVEs alongside results on existence, uniqueness and a priori estimates in Section \ref{sec:2.1}. The control problem in weak formulation is discussed and solved in Section \ref{sec:2.2}. In Section \ref{sec:3}, an application to an advertising model is presented, accompanied by numerical simulations in Section \ref{sec:3.1}. In Section \ref{sec:4} we discuss an application to an optimal execution problem. In Section \ref{sec:5}, we extend the weak formulation methodology to mean field games for SVEs, building on the approach of Carmona and Lacker: through the same Hamiltonian/BSDE representation of Section \ref{sec:2}, coupled with a fixed point argument over the population's law, we prove the existence of a solution of the MFG and its uniqueness under a monotonicity condition, and we construct an approximate Nash equilibrium for the associated $N$-player game, with an explicit rate under a Lipschitz dependence on the measure. Lastly, in Section \ref{sec:6} we specialize this construction to a competitive version of the advertising model of Section \ref{sec:3}, in which a continuum of firms interacts through the average goodwill of the market.

\medskip
\noindent \textbf{Notation.} We denote by $(\Omega, \mathcal{F}, \mathbb{P})$ a complete probability space. $\real^{n \times m}$ denotes the space of $(n\times m )$-matrices endowed with the norm $|A| = \sqrt{\textnormal{Tr}(AA^\top)}$ where $A^\top$ is the transpose of $A$ and $\textnormal{Tr}(\cdot)$ denotes the trace. For a fixed time-horizon $T>0$, we define $\Delta_T:=\{ (s,t) \in [0,T]^2: s \leq t \}$. We denote by $\mathbb S^2([0,T];\real^d)$ the space of $\real^d$-valued progressively measurable processes $Y$ such that
$$
\E \left[ \sup_{t \in [0,T]} |Y_t|^2 \right] < \infty
$$
and we simply write $\mathbb S^2([0,T])$ if $d=1$. We denote by $\mathbb H^2([0,T];\real^d)$ the space of $\real^d$-valued progressively measurable processes $Y$ such that
$$
\E \left[ \int_0^T |Y_t|^2dt \right] < \infty
$$
and we simply write $\mathbb H^2([0,T])$ if $d=1$. For a continuous local martingale $M$ with $M_0=0$, we denote by $\mathcal E(M)_t:=\exp\{M_t-\frac12\langle M\rangle_t\}$, $t\in[0,T]$, its stochastic exponential. For two probability measures $\mu,\nu$ on a common measurable space, we write $\mu \sim \nu$ to denote that $\mu$ and $\nu$ are equivalent (i.e.\ mutually absolutely continuous). For a set $E$, we denote by $2^E$ its power set. With the symbol $\mathscr{L}_\Prob(X)$, we denote the law of the random variable $X$ under the probability $\Prob$. For $z\in\real$, we denote by $z^+:=\max\{z,0\}$ its positive part.

\section{Control Problem}
\label{sec:2}
\subsection{Well-posedness of SVEs}
\label{sec:2.1}
Let $(\Omega,\mathcal F,\Prob)$ be a probability space and let $W$ be a standard Wiener process in $\real^d$ defined on it. Given a finite time horizon $T>0$, we denote by $\mathbb{F}=(\mathcal F_t)_{t\in[0,T]}$ the filtration generated by $W$, namely $\mathcal F_t=\sigma(W_s: s\in[0,t])$, augmented with the family of negligible sets of $\mathcal F$. Let us consider the following stochastic Volterra integral equation for an unknown process $X: \Omega \times [0,T] \to \real^n$:
\begin{equation}
\label{eq:SVE}
    X_t=x + \int_0^t K(s,t)b(s,X_s)ds + \int_0^tK(s,t)\sigma(s,X_s)dW_s, \quad t \in [0,T]
\end{equation}
where $x \in \real^n$ is the initial condition, $b:[0,T]\times\real^n \to \real^n$ and $\sigma:[0,T]\times\real^n \to \real^{n\times d}$ are measurable functions and $K:\Delta_T \to \real^{n \times n}$ is a measurable matrix kernel.

In the sequel, we always assume the following set of hypotheses.
\begin{hypotheses}
    \hypitem[Linear growth]{A.1} $|b(t,x)|+|\sigma(t,x)| \leq C_{b,\sigma}(1+|x|)$ for every $t\in[0,T]$, $x \in \real^n$;
    \hypitem[Lipschitz continuity]{A.2} $|b(t,x)-b(t,x')|+|\sigma(t,x)-\sigma(t,x')| \leq L|x-x'|$ for every $t \in [0,T]$, $x,x' \in \real^n$;
    \hypitem[Square integrability of the kernel]{A.3} $K$ satisfies
    \[
        \begin{aligned}
            &\sup_{t \in [0,T]} \int_0^t |K(s,t)|^2ds < \infty, \\
                        & \lim_{\eps \downarrow 0} \sup_{t \in [0,T]} \int_{(t-\eps)^+}^{t} |K(s,t)|^2ds = 0.
        \end{aligned}
    \]
\end{hypotheses}
For convolution kernels, namely $K(s,t)=G(t-s)$ for a measurable $G:(0,T]\to\real^{n\times n}$, Assumption \hyp{A.3} is equivalent to $G\in L^2(0,T)$. We collect some scalar examples, to which we refer in the sequel.
\begin{example}
\label{ex:convolution kernels}
    \begin{itemize}
        \item[(i)] Every bounded kernel, for instance the exponential kernel
        $$
        G(t) = e^{-\beta t}, \quad t \in (0,T],
        $$
        for $\beta > 0$.
        \item[(ii)] The fractional kernel
        $$
        G(t) = \frac{1}{\Gamma(\alpha)}t^{\alpha -1}, \quad t \in (0,T],
        $$
        for $\alpha \in (\frac{1}{2},1)$.
        \item[(iii)] Given a kernel $G_1$ satisfying \hyp{A.3} and a locally Lipschitz kernel $G_2$, then $G=G_1G_2$ satisfies \hyp{A.3}. One important example of this arises when $G_1$ is the fractional kernel and $G_2$ is the exponential kernel: the gamma kernel
        $$
        G(t) = \frac{1}{\Gamma(\alpha)}e^{-\beta t}t^{\alpha -1}, \quad t \in (0,T].
        $$
        for $\beta>0$ and $\alpha \in (\frac{1}{2},1)$.
        \item[(iv)] The delayed kernel
        $$
        G(t) = G_0(t-\delta)\,\mathbf{1}_{\{t\geq\delta\}}, \quad t \in (0,T],
        $$
        for $G_0\in L^2(0,T)$ and $\delta\in(0,T)$. The simplest instance is obtained for $G_0 \equiv 1$, which gives $G(t)=\mathbf{1}_{\{t\geq\delta\}}$.
    \end{itemize}
\end{example}

\begin{example}
    An example of a singular non-convolution kernel satisfying \hyp{A.3} is:
    $$
    K(s,t) = \frac{1}{(t-s)^\alpha s^\beta}
    $$
    for all $\alpha,\beta \in \real$ such that $\alpha < \frac{1}{2}$, $\beta < \frac{1}{2}$ and $\alpha + \beta < \frac{1}{2}$.
\end{example}

\noindent The following theorem summarizes well-known results in Volterra equations regarding a priori estimates and well-posedness to Equation \eqref{eq:SVE}.

\begin{theorem}
    \label{thm:SVE well-posedness}
    Assume that \hyp{A.1}--\hyp{A.3} hold. Then, there exists a unique $\mathbb{F}$-progressive strong solution to \eqref{eq:SVE} such that
    $$
    \sup_{t \in [0,T]} \E[ |X_t|^q ] < \infty
    $$
    for every $q \geq 1$.
\end{theorem}
\begin{proof}
    It follows from \cite[Theorem 3.1]{Zhang_volterra_banach}, applied with $\kappa_1(t,s)=\kappa_2(t,s)=C(|K(s,t)|+|K(s,t)|^2)$, extended by zero outside $\Delta_T$, which belongs to the class $\mathcal K_0$ of \cite{Zhang_volterra_banach} by \hyp{A.3}.
\end{proof}

\noindent In Section \ref{sec:5}, we will also need the continuity of the trajectories of the solution to \eqref{eq:SVE}. To this end, we consider the following H\"older-type regularity condition on the kernel: there exist $C_K>0$ and $\theta>0$ such that
\begin{equation}
\label{eq:holder kernel}
    \int_0^t |K(s,t')-K(s,t)|^2ds+\int_t^{t'}|K(s,t')|^2ds \leq C_K |t'-t|^\theta, \quad 0 \leq t < t' \leq T.
\end{equation}
For convolution kernels $K(s,t)=G(t-s)$, \eqref{eq:holder kernel} is implied by the standard condition \cite[(2.5)]{affine_volterra}, under which the path continuity of stochastic convolutions is proved in \cite[Lemma 2.4]{affine_volterra}. The following theorem extends this result to general, possibly non-convolution, kernels satisfying \eqref{eq:holder kernel}. The proof follows the same argument, which does not actually rely on the convolution structure of the kernel, and we sketch it for completeness.

\begin{theorem}
\label{thm:SVE continuous}
    Assume that \hyp{A.1}--\hyp{A.3} hold and that $K$ satisfies \eqref{eq:holder kernel}. Then, there exists a unique continuous $\mathbb{F}$-progressive strong solution to \eqref{eq:SVE} such that
    $$
    \E\left[ \sup_{t \in [0,T]} |X_t|^q \right] < \infty
    $$
    for every $q \geq 1$.
\end{theorem}
\begin{proof}
    Let $X$ be the solution given by Theorem \ref{thm:SVE well-posedness}. By \hyp{A.1} and Theorem \ref{thm:SVE well-posedness}, $\sup_{s\in[0,T]}\E[|b(s,X_s)|^p+|\sigma(s,X_s)|^p]<\infty$ for every $p\geq2$. For $0\leq t<t'\leq T$, we write
    $$
    X_{t'}-X_t=\int_0^t\big(K(s,t')-K(s,t)\big)\big[b(s,X_s)ds+\sigma(s,X_s)dW_s\big]+\int_t^{t'}K(s,t')\big[b(s,X_s)ds+\sigma(s,X_s)dW_s\big].
    $$
    By the Cauchy--Schwarz inequality for the Lebesgue integrals, the Burkholder--Davis--Gundy and Minkowski inequalities for the stochastic integrals, and \eqref{eq:holder kernel}, we get, for every $p\geq2$,
    $$
    \E\big[|X_{t'}-X_t|^p\big]\leq C\Big(\int_0^t|K(s,t')-K(s,t)|^2ds+\int_t^{t'}|K(s,t')|^2ds\Big)^{p/2}\leq C|t'-t|^{\theta p/2}.
    $$
    Choosing $p>2/\theta$, Kolmogorov's continuity criterion yields a continuous modification $\widetilde X$ of $X$ such that $\E[\sup_{t\in[0,T]}|\widetilde X_t|^p]$ is finite, hence with finite moments of every order. Moreover, $\widetilde X$ is progressive, being continuous and adapted, and it is still a strong solution to \eqref{eq:SVE}, since $\widetilde X=X$ $dt\otimes\Prob$-a.e.\ and the right-hand side of \eqref{eq:SVE} only depends on the $dt\otimes\Prob$-equivalence class of $X$. Finally, two continuous solutions are modifications of each other by Theorem \ref{thm:SVE well-posedness}, hence they are indistinguishable.
\end{proof}

\begin{remark}
\label{rmk:only well-posedness}
Assumptions \hyp{A.1}--\hyp{A.3} are used in the sequel only through the conclusions of Theorem \ref{thm:SVE well-posedness}, namely the existence of a unique strong solution with finite moments of every order, and, in Section \ref{sec:5}, through the path continuity of Theorem \ref{thm:SVE continuous}. Hence, all the results of the paper remain valid for any coefficients $b,\sigma$ and kernel $K$ for which these conclusions hold.
\end{remark}

\subsection{Weak formulation}
\label{sec:2.2}
As in the previous section, we work in the reference probability space $(\Omega,\mathcal{F},\Prob)$, in which a Wiener process $W$ in $\real^d$ is defined, and we denote by $X$ the solution to \eqref{eq:SVE} given by Theorem \ref{thm:SVE well-posedness}, where $b,\sigma,K$ satisfy \hyp{A.1}--\hyp{A.3}.
Unlike the strong formulation of a stochastic control problem, in the weak formulation an admissible control system is not only a control process, but a probability space on which the controlled state equation holds. More precisely, we start by introducing the following space
$$
\mathcal{A} = \{ \alpha:\Omega\times [0,T] \to A \subset\real^k, \quad \mathbb{F}\text{-progressive} \}
$$
where $A\subset\real^k$ is the control set, for which we assume that
\begin{hypotheses}
    \hypitem[Control set]{A.4} $A$ is compact.
\end{hypotheses}
We consider a measurable function $r:[0,T]\times\real^n\times A \to \real^d$ and we assume that
\begin{hypotheses}
    \hypitem[Girsanov integrand]{A.5} There exists $C_r>0$ such that $|r(t,x,a)|\leq C_r$ for every $t \in [0,T]$, $x \in \real^n$, $a \in A$, and $a\mapsto r(t,x,a)$ is continuous for every $t \in [0,T]$, $x \in \real^n$.
\end{hypotheses}
For any $\alpha \in \mathcal{A}$, we define the following change of probability
\begin{equation}
\label{eq:Girsanov change of probability}
    \begin{aligned}
        L^\alpha_t & = \exp\left\{ \int_0^t r(s,X_s,\alpha_s)dW_s - \frac{1}{2}\int_0^t |r(s,X_s,\alpha_s)|^2ds \right\}, \\[0.02cm]
    \rm{d}\Prob^\alpha & = L_T^\alpha\, \rm{d}\Prob.
    \end{aligned}
\end{equation}
By Girsanov's theorem, due to the boundedness of $r$, we can conclude that the process
\begin{equation}
\label{eq:new bm under p^alpha}
    W^\alpha_t = W_t - \int_0^t r(s,X_s,\alpha_s)ds
\end{equation}
is a Brownian motion under the new probability $\Prob^\alpha$. Now, the dynamics of $X$ under $\Prob^\alpha$ become
\begin{equation}
\label{eq:SVE under P^alpha}
    X_t= x + \int_0^t K(s,t)[b(s,X_s) + \sigma(s,X_s)r(s,X_s,\alpha_s)]ds + \int_0^tK(s,t)\sigma(s,X_s)dW_s^\alpha, \quad t \in [0,T].
\end{equation}
\begin{remark}
\label{rmk:admissible control}
    The strong solution $X$ to \eqref{eq:SVE} on the reference probability space $(\Omega,\mathcal F,\Prob)$ is, for every $\alpha\in\mathcal A$, a weak solution to the controlled equation \eqref{eq:SVE under P^alpha} on the probability space $(\Omega,\mathcal F,\Prob^\alpha)$, with Brownian motion $W^\alpha$. Throughout this paper, we restrict our attention to admissible control systems obtained through an equivalent change of probability measure on the fixed reference stochastic basis. Since the reference probability space, the filtration, the Brownian motion $W$ and the state process $X$ are fixed once and for all, each admissible control system is uniquely determined by the control process $\alpha$ through \eqref{eq:Girsanov change of probability}--\eqref{eq:new bm under p^alpha}. We therefore identify the admissible control system with $\alpha$ and refer to every $\alpha\in\mathcal A$ as an admissible control. All optimality results below are understood with respect to this class of admissible control systems.
\end{remark}
\noindent Let $f:[0,T]\times \real^n \times A \to \real$ and $g:\real^n\to \real$ be measurable functions for which we assume that
\begin{hypotheses}
    \hypitem[Growth and continuity of the gains]{A.6} There exist $C_{f,g}>0$ and $p\geq1$ such that
    \[
        |f(t,x,a)|+|g(x)| \leq C_{f,g}(1+|x|^p), \quad t \in [0,T],\ x \in \real^n,\ a \in A,
    \]
    and $a\mapsto f(t,x,a)$ is continuous for every $t \in [0,T]$, $x \in \real^n$.
\end{hypotheses}
We consider the following gain functional, defined for every $\alpha \in \mathcal A$,
\begin{equation}
\label{eq:gain functional}
J(\alpha)  = \E^\alpha\left[ \int_0^T f(t,X_t,\alpha_t)dt + g(X_T) \right],
\end{equation}
where $\E^\alpha$ is the expectation under $\Prob^\alpha$, and we define the value of the control problem as
\begin{equation}
\label{eq:value}
v_0  = \sup_{\alpha \in \mathcal A} J(\alpha).
\end{equation}
\begin{remark}
\label{rmk:integrability under P^alpha}
    Under condition \hyp{A.6}, the gain functional $J$ is well defined for every $\alpha \in \mathcal A$. Indeed, $L^\alpha=\mathcal E\big(\int_0^\cdot r(s,X_s,\alpha_s)\,dW_s\big)$ and, since $|r|\le C_r$, for every $q\geq1$ we have
    $$
    (L^\alpha_T)^q=\mathcal E\Big(q\int_0^\cdot r(s,X_s,\alpha_s)\,dW_s\Big)_T\exp\Big\{\frac{q(q-1)}{2}\int_0^T|r(s,X_s,\alpha_s)|^2ds\Big\},
    $$
    so that $\E[(L^\alpha_T)^q]\le e^{q(q-1)TC_r^2/2}$. Hence, by the Cauchy--Schwarz inequality and Theorem \ref{thm:SVE well-posedness},
    $$
    \E^\alpha\left[\int_0^T|f(t,X_t,\alpha_t)|\,dt+|g(X_T)|\right]\le C\,\E\big[(L^\alpha_T)^2\big]^{1/2}\Big(1+\sup_{t\in[0,T]}\E\big[|X_t|^{2p}\big]\Big)^{1/2}<\infty .
    $$
\end{remark}

Similarly to the Markovian case, we solve the control problem using BSDEs. To this end, we define the Hamiltonian function $H:[0,T]\times\real^n \times \real^d \to \real$ as
\begin{equation}
\label{eq:hamiltonian}
    H(t,x,z) = \sup_{a \in A} [ f(t,x,a) + z\cdot r(t,x,a) ], \quad t \in [0,T], x \in \real^n, z \in \real^d
\end{equation}
and consider the following BSDE in $(\Omega,\mathcal{F},\Prob)$
\begin{equation}
\label{eq:bsde}
    \begin{dcases}
        -dY_t = H(t,X_t,Z_t)dt - Z_t dW_t, \quad t \in [0,T] \\
        Y_T = g(X_T).
    \end{dcases}
\end{equation}
We collect in the following lemma the properties of the Hamiltonian needed in the sequel, together with the integrability of the data of \eqref{eq:bsde}.
\begin{lemma}
\label{lemma:well-posedness of bsde}
    Assume that \hyp{A.1}--\hyp{A.6} hold. We have
    \begin{itemize}
        \item[(i)] $|H(t,x,z)-H(t,x,z')| \leq C_r|z-z'|$ for every $t \in [0,T]$, $x \in \real^n$, $z,z' \in \real^d$;
        \item[(ii)] $H(\cdot,\cdot,z)$ is Borel measurable on $[0,T]\times\real^n$ and $H(t,X_t,z)$ is progressive, for every $z \in \real^d$;
        \item[(iii)] there exists a measurable function $\widehat{\alpha}:[0,T]\times\real^n \times \real^d \to A$ such that
        \begin{equation}
        \label{eq:maximizer}
            H(t,x,z) = f(t,x,\widehat{\alpha}(t,x,z)) + z \cdot r(t,x,\widehat{\alpha}(t,x,z)), \quad t \in [0,T],\ x \in \real^n,\ z \in \real^d;
        \end{equation}
        \item[(iv)] $H(t,X_t,0) \in \mathbb H^2([0,T])$;
        \item[(v)] $g(X_T) \in L^2(\Prob)$.
    \end{itemize}
\end{lemma}
\begin{proof}
These are well-known results; we give the proof for the sake of completeness.
\\\\
    \textit{(i)} Fix $t \in [0,T],x \in \real^n, z,z' \in \real^d$ and consider
    $$
    H(t,x,z)-H(t,x,z') = \sup_{a \in A} [ f(t,x,a) + z\cdot r(t,x,a) ] - \sup_{a \in A} [ f(t,x,a) + z'\cdot r(t,x,a) ]
    $$
    By definition of supremum, for any $\eps > 0$ there exists $a_\eps \in A$ such that
    $$
    f(t,x,a_\eps) + z\cdot r(t,x,a_\eps) \geq \sup_{a \in A} [ f(t,x,a) + z\cdot r(t,x,a) ] - \eps
    $$
    Moreover
    $$
    \sup_{a \in A} [ f(t,x,a) + z'\cdot r(t,x,a) ] \geq f(t,x,a_\eps) + z'\cdot r(t,x,a_\eps)
    $$
    so that
    \begin{align*}
        H(t,x,z)-H(t,x,z') & \leq f(t,x,a_\eps) + z\cdot r(t,x,a_\eps) + \eps - f(t,x,a_\eps) - z'\cdot r(t,x,a_\eps) \\
        & = (z-z')\cdot r(t,x,a_\eps) + \eps \leq C_r|z-z'| + \eps
    \end{align*}
    by the boundedness of the function $r$. Sending $\eps$ to $0$, we find the first inequality. Then, by changing the roles of $z$ and $z'$, we find the other inequality and have the thesis.
    \\\\
    \textit{(ii)} Fix $z\in\real^d$. Since $A$ is separable, it admits a countable dense subset $A_0$. By \hyp{A.4}--\hyp{A.6}, the map $a\mapsto f(t,x,a)+z\cdot r(t,x,a)$ is continuous on $A$ for every $(t,x)$, so that
    $$
    H(t,x,z) = \sup_{a\in A_0} [f(t,x,a) + z\cdot r(t,x,a)], \quad t \in [0,T],\ x \in \real^n.
    $$
    The right-hand side is the supremum of countably many Borel functions of $(t,x)$. Hence $H(\cdot,\cdot,z)$ is Borel measurable, and $H(t,X_t,z)$ is progressive since $X$ is progressive.
        \\\\
    \textit{(iii)} For every $(t,x,z)$, the map $a\mapsto f(t,x,a)+z\cdot r(t,x,a)$ is continuous on the compact set $A$ by \hyp{A.4}--\hyp{A.6}, so that the supremum defining $H(t,x,z)$ is attained, namely $H(t,x,z)\in\{f(t,x,a)+z\cdot r(t,x,a):a\in A\}$. Moreover, $H$ is measurable on $[0,T]\times\real^n\times\real^d$, since it is Borel measurable in $(t,x)$ by (ii) and continuous in $z$ by (i). Hence, Filippov's implicit function theorem \cite[Theorem A.10.2]{Cohen_elliott} yields a measurable function $\widehat\alpha$ satisfying \eqref{eq:maximizer}.
    \\\\
    \textit{(iv)} By Theorem \ref{thm:SVE well-posedness} \begin{align*}
        \E\left[\int_0^T |H(t,X_t,0)|^2dt \right] & = \E\left[\int_0^T |\sup_{a \in A}f(t,X_t,a)|^2dt \right]   \leq C\, \E\left[\int_0^T (1+|X_t|^{2p})dt \right] \\
        & \leq C\left( 1 +T \sup_{t \in [0,T]}\E[|X_t|^{2p}] \right) < \infty
    \end{align*}
    \\\\
    \textit{(v)} $\E[ g(X_T)^2 ]  \leq C(1 + \E[|X_T|^{2p}]) < \infty$ by Theorem \ref{thm:SVE well-posedness}.
\end{proof}

As a consequence of the previous lemma, under the growth condition \hyp{A.6}, we can state the well-posedness of \eqref{eq:bsde}.
\begin{theorem}
\label{thm:bsde well-posedness}
    Assume that \hyp{A.1}--\hyp{A.6} hold. Then, there exists a unique solution $(Y,Z) \in \mathbb S^2([0,T])\times \mathbb H^2([0,T];\real^d)$ to \eqref{eq:bsde}, where $Y,Z$ are $\mathbb{F}$-progressive.
\end{theorem}
\begin{proof}
    This is a consequence of Lemma \ref{lemma:well-posedness of bsde} and standard results in the literature of BSDEs such as \cite[Theorem 6.2.1]{Pham_book}.
\end{proof}

\begin{remark}
\label{rmk:Y_0 deterministic}
    Notice that $Y_0$ is deterministic, since it is measurable with respect to $\mathcal{F}_0$, which only contains events of probability zero or one.
\end{remark}

The following theorem explains how the solution of the BSDE \eqref{eq:bsde} is related to the value of the optimal control problem.
\begin{theorem}
\label{thm:value function and bsde}
    Assume that \hyp{A.1}--\hyp{A.6} hold. Then, $Y_0 = v_0$. Moreover, for every measurable function $\widehat{\alpha}$ satisfying \eqref{eq:maximizer}, the process $\widehat{\alpha}_t := \widehat{\alpha}(t,X_t,Z_t)$ is an optimal control, namely $J(\widehat\alpha)=v_0$.
\end{theorem}
\begin{proof}
    Fix an admissible control $\alpha \in \mathcal A$. Writing \eqref{eq:bsde} in integral form between $0$ and $T$ and introducing the process $W^\alpha$ given in \eqref{eq:new bm under p^alpha}, we get
    $$
    Y_0 = g(X_T) + \int_0^T [H(t,X_t,Z_t)-r(t,X_t,\alpha_t)\cdot Z_t]dt - \int_0^T Z_tdW_t^\alpha .
    $$
    Adding and subtracting $f(t,X_t,\alpha_t)$ in the first integral, we obtain
    $$
    Y_0 = \int_0^Tf(t,X_t,\alpha_t)dt + g(X_T) + \int_0^T \Delta^\alpha_t\,dt - \int_0^T Z_tdW_t^\alpha, \qquad \Delta^\alpha_t:=H(t,X_t,Z_t)-f(t,X_t,\alpha_t)-Z_t\cdot r(t,X_t,\alpha_t).
    $$
    We take the expectation $\E^\alpha$ under the probability $\Prob^\alpha$. The first two terms are integrable by Remark \ref{rmk:integrability under P^alpha}, and the stochastic integral has zero $\Prob^\alpha$-expectation. Indeed, by the Cauchy--Schwarz inequality,
    $$
    \E^\alpha\left[\Big(\int_0^T|Z_t|^2dt\Big)^{1/2}\right]\le \E\big[(L^\alpha_T)^2\big]^{1/2}\,\E\left[\int_0^T|Z_t|^2dt\right]^{1/2}<\infty,
    $$
    so that, by the Burkholder--Davis--Gundy inequality, the $\Prob^\alpha$-local martingale $\int_0^\cdot Z_t\,dW^\alpha_t$ has an integrable running supremum and is therefore a true martingale. Since $Y_0$ is deterministic by Remark \ref{rmk:Y_0 deterministic}, we obtain
    \begin{equation}
    \label{eq:verification identity}
    Y_0 = J(\alpha) + \E^\alpha\left[ \int_0^T \Delta^\alpha_t\,dt \right], \qquad \alpha\in\mathcal A.
    \end{equation}
    By definition of the Hamiltonian, $\Delta^\alpha\geq0$, so that $Y_0 \geq J(\alpha)$ for every $\alpha\in\mathcal A$, and hence $Y_0 \geq v_0$. Now, let $\widehat\alpha$ be any measurable function satisfying \eqref{eq:maximizer}. The process $\widehat{\alpha}_t=\widehat{\alpha}(t,X_t,Z_t)$ belongs to $\mathcal A$, since $\widehat\alpha$ is measurable and $(X,Z)$ is progressive, and $\Delta^{\widehat\alpha}\equiv0$ by \eqref{eq:maximizer}. Hence, \eqref{eq:verification identity} gives $Y_0 = J(\widehat\alpha)\leq v_0$, and we conclude that $Y_0 = v_0 = J(\widehat\alpha)$.
\end{proof}

\noindent Theorem \ref{thm:value function and bsde} characterizes the value of the control problem at the initial time. The same argument, with conditional expectations, provides the value at every time $t\in[0,T]$.
\begin{proposition}
\label{prop:dynamic value}
    Assume that \hyp{A.1}--\hyp{A.6} hold and let $\widehat\alpha$ be an optimal control as in Theorem \ref{thm:value function and bsde}. For $t\in[0,T]$ and $\alpha\in\mathcal A$, set
    $$
    J_t(\alpha):=\E^\alpha\left[\int_t^T f(s,X_s,\alpha_s)ds+g(X_T)\,\Big|\,\mathcal F_t\right], \qquad V_t:=\operatorname*{ess\,sup}_{\alpha\in\mathcal A}J_t(\alpha).
    $$
    Then, for every $t\in[0,T]$,
    $$
    Y_t=V_t=J_t(\widehat\alpha), \quad \Prob\text{-a.s.}
    $$
\end{proposition}
\begin{proof}
    Fix $t\in[0,T]$ and $\alpha\in\mathcal A$. Writing \eqref{eq:bsde} in integral form between $t$ and $T$ and arguing as in the proof of Theorem \ref{thm:value function and bsde}, we get
    $$
    Y_t = \int_t^Tf(s,X_s,\alpha_s)ds + g(X_T) + \int_t^T \Delta^\alpha_s\,ds - \int_t^T Z_s\,dW_s^\alpha,
    $$
    where $\Delta^\alpha\geq0$ is defined therein. We take the conditional expectation under $\Prob^\alpha$ given $\mathcal F_t$. The first two terms are $\Prob^\alpha$-integrable by Remark \ref{rmk:integrability under P^alpha}, the conditional expectation of the third one is well defined since $\Delta^\alpha\geq0$, and the stochastic integral is a $\Prob^\alpha$-martingale, as shown in the proof of Theorem \ref{thm:value function and bsde}. Since $Y_t$ is $\mathcal F_t$-measurable and $\Prob^\alpha\sim\Prob$, we obtain
    $$
    Y_t = J_t(\alpha) + \E^\alpha\left[\int_t^T\Delta^\alpha_s\,ds\,\Big|\,\mathcal F_t\right] \geq J_t(\alpha), \quad \Prob\text{-a.s.},
    $$
    and, by the arbitrariness of $\alpha$, $Y_t\geq V_t$. On the other hand, $\Delta^{\widehat\alpha}\equiv0$ by \eqref{eq:maximizer}, so that $Y_t=J_t(\widehat\alpha)\leq V_t$, and the claim follows.
\end{proof}
\noindent In particular, the continuous process $Y$ is a version of the value process $(V_t)_{t\in[0,T]}$, and the optimal control $\widehat\alpha$ attains the essential supremum at every time $t\in[0,T]$. By optional sampling, the same holds at every stopping time with values in $[0,T]$.

\begin{remark}
\label{rmk:no value function}
    Unlike the Markovian case, we do not introduce a value function $v(t,x)$ for $t\in(0,T]$. Defining it as in the Markovian case would amount to restarting \eqref{eq:SVE} at time $t$ from the state $x$, thus discarding the dependence of the future dynamics on the past trajectory, which persists through the kernel. Indeed, for $s\in[t,T]$, the solution of \eqref{eq:SVE} satisfies
    $$
    X_s = x + \int_0^t K(u,s)b(u,X_u)du + \int_0^t K(u,s)\sigma(u,X_u)dW_u + \int_t^s K(u,s)b(u,X_u)du + \int_t^s K(u,s)\sigma(u,X_u)dW_u,
    $$
    where the sum of the first three terms is an $\mathcal F_t$-measurable random curve in $s$, which cannot be summarized by $X_t$; this curve is the state variable of the lifting approaches (see, e.g., \cite{Viens_Zhang_lifting}). In our setting, the role of the value function is played by the process $Y$: by Proposition \ref{prop:dynamic value}, $Y_t$ is the value of the control problem at time $t$, and it depends in general on the whole past of the noise up to time $t$, and not only on $X_t$. For instance, when $K\equiv I_n$ is the identity matrix, $X$ is a Markov process and one recovers $Y_t=v(t,X_t)$, where $v$ is the classical value function.
\end{remark}

\begin{remark}
\label{rmk:method}
    Theorem \ref{thm:value function and bsde} suggests a method for solving the control problem in weak formulation: one writes the Hamiltonian, computes a measurable maximizer $\widehat\alpha$, and solves the BSDE \eqref{eq:bsde}; the optimal control is then $\widehat\alpha(t,X_t,Z_t)$. In the applications of Sections \ref{sec:3} and \ref{sec:4}, the maximizer is computed explicitly.
\end{remark}

\section{Advertising model}
\label{sec:3}
In this section, as an application of the theory developed so far, we formulate an advertising model that extends the classical Nerlove–Arrow model \cite{Nerlove_arrow} to the stochastic and memory-dependent regime. We consider a company that wishes to invest in the stock of goodwill of a product, or, put more simply, the company aims to launch an advertising campaign to increase the popularity and reputation of a product. In doing so, we want to model two key phenomena that are often observed empirically:
\begin{itemize}
    \item[1.] Uncertainties on the consumers' side: the word-of-mouth phenomenon and the lure/repulsion effect are crucial.
    \item[2.] Advertising effects are persistent: past advertising expenditures have a relevant impact on current sales. This is known as the ``carryover'' effect.
\end{itemize}
While the first phenomenon can be accounted for by introducing a stochastic perturbation in the evolution of the goodwill, for the second, various approaches have been proposed. Many works focus on the modeling of the carryover effects through a delay term (see, for instance, \cite{Gozzi_Marinelli_adv, Gozzi_adv_2, Guatteri_masiero_adv}), whereas other approaches represent the memory effect via a convolution term (see \cite{Giordano_adv_volterra, Hartlo_adv_convolution}, the first of which deals with LQ control for SVEs). In our work, we choose the latter strategy.

As usual, we start in a reference probability space $(\Omega,\mathcal{F},\Prob)$ in which a real Wiener process $W$ is defined and we consider the following SVE
\begin{equation}
\label{eq:advertising SVE in reference prob space}
    X_t = x  -\beta\int_0^t G(t-s) X_sds + \sigma\int_0^t G(t-s)X_sdW_s
\end{equation}
where $X$ is the level of goodwill with starting value $x>0$, $\beta>0$ is the decay rate of the goodwill in the absence of investments, the kernel $G$ models the carryover effect and the multiplicative structure of the noise models the word-of-mouth phenomenon with $\sigma >0$ being the advertising volatility. We assume that
\begin{hypotheses}
    \hypitem[Completely monotone kernel]{CM} $G:(0,\infty)\to[0,\infty)$ is completely monotone, i.e.\ $G$ is infinitely differentiable and $(-1)^kG^{(k)}(t)\geq0$ for every $t>0$ and $k\in\Nat$, and there exist $\eps,\theta,C>0$ such that
    \[
    \int_0^T G(s)^{2+\eps}ds<\infty, \qquad \int_0^T |G(s+h)-G(s)|^2ds \leq C h^\theta, \quad h\in(0,T).
    \]
\end{hypotheses}
Assumption \hyp{CM} is satisfied by the exponential, fractional and gamma kernels of Example \ref{ex:convolution kernels}(i)--(iii), and it guarantees the nonnegativity of the goodwill, which is necessary for the model to be meaningful. Now, fix a $u \in \mathcal A$ and consider the function $r(a)  = \frac{\eta}{\sigma} a$ appearing in the definition of the new probability $\Prob^u$ given by \eqref{eq:Girsanov change of probability}. Introducing the associated $\Prob^u$-Wiener process $W^u$ as in \eqref{eq:new bm under p^alpha}, the SVE \eqref{eq:advertising SVE in reference prob space} becomes
\begin{equation}
        \label{eq:advertising SVE}
    X_t = x + \int_0^t G(t-s)[-\beta X_s + \eta X_s u_s]ds + \sigma\int_0^t G(t-s)X_sdW_s^u
\end{equation}
where $u$ is the investment in the advertising campaign and $\eta>0$ is the efficiency of the advertising campaign.

\begin{proposition}
\label{prop:nonnegativity goodwill}
    Assume \hyp{CM}. Then, $X$ admits a continuous version such that $\Prob^u(X_t\geq0 \ \text{for every } t\in[0,T])=1$ for every $u\in\mathcal A$.
\end{proposition}
\begin{proof}
    Assumption \hyp{CM} implies \hyp{A.3} and, by H\"older's inequality, \eqref{eq:holder kernel}, so that $X$ has continuous trajectories by Theorem \ref{thm:SVE continuous}. Since $\Prob^u\sim\Prob$, it suffices to prove the claim under $\Prob$, where $X$ solves the uncontrolled equation \eqref{eq:advertising SVE in reference prob space}. This is the Volterra geometric Brownian motion of \cite[Example 3.8]{Alfonsi_nonnegativity}, which is nonnegative by \cite[Theorem 3.5]{Alfonsi_nonnegativity}.
\end{proof}

\begin{remark}\label{rmk:comment on nonnegativity of goodwill}
Notice that the nonnegativity of the goodwill under every $\Prob^u$ is a property of the uncontrolled equation \eqref{eq:advertising SVE in reference prob space} only: in the weak formulation, the controls act through equivalent changes of probability, which do not modify the null sets. In a strong formulation, instead, one would need a nonnegativity result for the controlled SVE \eqref{eq:advertising SVE}, whose drift $(-\beta+\eta u_s)X_s$ has a random coefficient, and this case is not covered by \cite{Alfonsi_nonnegativity}.
\end{remark}

The company aims at finding an advertising strategy (i.e. the investment $u$) that maximizes both the cumulative and terminal profit generated by goodwill, while penalizing advertising expenditures. This leads to the following gain functional
\begin{equation}
    \label{eq:advertising functional}
    J(u) = \E^u\left[ \int_0^T (\gamma X_s - \delta u_s^2)ds + \lambda X_T \right]
\end{equation}
where $\E^u$ is the expectation under $\Prob^u$, $\gamma,\lambda>0$ represent, respectively, the instantaneous and terminal profit rates associated with the goodwill process $X$ and $\delta>0$ measures the cost of advertising investment. We are in the setting of the weak formulation for stochastic control discussed in the previous section. Here, we have
\begin{align*}
    b(x)  = -\beta x,  \quad \sigma (x) = \sigma x, \quad f(x,a)  = \gamma x - \delta a^2, \quad g(x)  = \lambda x.
\end{align*}
We assume that $A = [0,M]$, where $M>0$ represents the maximum amount the company is willing to invest in a product campaign. With this choice, Assumptions \hyp{A.1}--\hyp{A.6} are satisfied, \hyp{A.3} being implied by \hyp{CM}. The Hamiltonian takes the following form
\begin{equation}
    \label{eq:hamiltonian advertising}
    H(x,z) = \sup_{a \in [0,M]} \left\{ \gamma x - \delta a^2 + z \frac{\eta}{\sigma}a \right\}, \quad x \in \real, z \in \real.
\end{equation}
In this simple case, we can compute the supremum explicitly by distinguishing three cases depending on the value of $z$, to show that

\begin{equation}
\label{eq:hamiltonian in advertising}
    H(x,z) = \begin{dcases}
        \gamma x, & z \leq 0 \\
        \gamma x + \frac{\eta^2}{4\delta\sigma^2}z^2, & 0 < z \leq 2\frac{M\delta \sigma}{\eta} \\[0.2cm]
        \gamma x + \frac{\eta}{\sigma}Mz-\delta M^2, & z > 2\frac{M\delta \sigma}{\eta}.
    \end{dcases}
\end{equation}
Moreover, we can find a measurable function $\widehat{u}(z)$ such that $H(x,z)=f(x,\widehat{u}(z)) + z  r(\widehat{u}(z))$, that is
\begin{equation}
\label{eq:hat u in advertising}
    \widehat{u}(z) = \begin{dcases}
        0, & z \leq 0 \\
         \frac{\eta}{2\delta\sigma}z, & 0 < z \leq 2\frac{M\delta \sigma}{\eta} \\[0.2cm]
        M, & z > 2\frac{M\delta \sigma}{\eta}.
    \end{dcases}
\end{equation}
By solving the associated BSDE
\begin{equation}
\label{eq:bsde_adv}
    \begin{dcases}
        -dY_t = H(X_t,Z_t)dt - Z_t dW_t, \quad t \in [0,T] \\
        Y_T = \lambda X_T
    \end{dcases}
\end{equation}
and defining $\widehat{u}_t = \widehat{u}(Z_t)$, by Theorem \ref{thm:value function and bsde}, we can affirm that $\widehat u$ is an optimal control and $Y_0 = J(\widehat u) = \sup_{u \in \mathcal A} J(u)$.

\subsection{Numerical simulations}
\label{sec:3.1}
We approximate the solution numerically by means of discretization schemes for Volterra equations (see \cite{discretization_volterra}) and BSDEs (see \cite{discretization_BSDEs}). We wish to simulate the goodwill $X$ in the reference probability space $(\Omega,\mathcal F,\Prob)$ since it is decoupled from the control process $u$. In said probability space the dynamics of $X$ are given by \eqref{eq:advertising SVE in reference prob space}. To this end, we fix a grid $\pi_N = \{0=t_0 < t_1 < \dots < t_{N-1} < t_N = T \} \subset [0,T]$ and define $\{X^N_{t_{k}}\}_{k=0}^N $ to be an approximation of $X_t$ in the points of the grid. A time-discretization of Euler type yields
$$
X^N_{t_{k+1}} = x  -\beta\sum_{i=0}^k G(t_{k+1}-t_i)X_{t_i}^N\Delta t_{i+1} + \sigma \sum_{i=0}^k G(t_{k+1}-t_i)X_{t_i}^N\Delta W_{i+1}
$$
with $X^N_{t_0}=x$ and where $\Delta t_{i+1} := t_{i+1}-t_i$, $\Delta W_{i+1} := W_{t_{i+1}}-W_{t_i}$.
Concerning the BSDE, let $\{(Y^N_{t_{k}},Z_{t_k}^N)\}_{k=0}^N$ be an approximation of $(Y_t,Z_t)$ in the points of the grid. Then, a backward scheme on \eqref{eq:bsde_adv} gives, starting from $Y_{t_{N}}^N = g(X^N_{t_N})=\lambda X^N_{t_N}$
$$
\begin{dcases}
    Z^N_{t_k} = \frac{1}{\Delta t_{k+1}} \E\left[ Y^N_{t_{k+1}}\Delta W_{k+1} \big| \mathcal{F}_{t_k} \right] \\[0.2cm]
    Y_{t_k}^N = \E\left[ Y_{t_{k+1}}^N \big| \mathcal{F}_{t_k} \right] + H(X_{t_k}^N,Z_{t_k}^N)\Delta t_{k+1}
\end{dcases}
$$
\begin{figure}[H]
    \centering
    \includegraphics[width=0.9\linewidth]{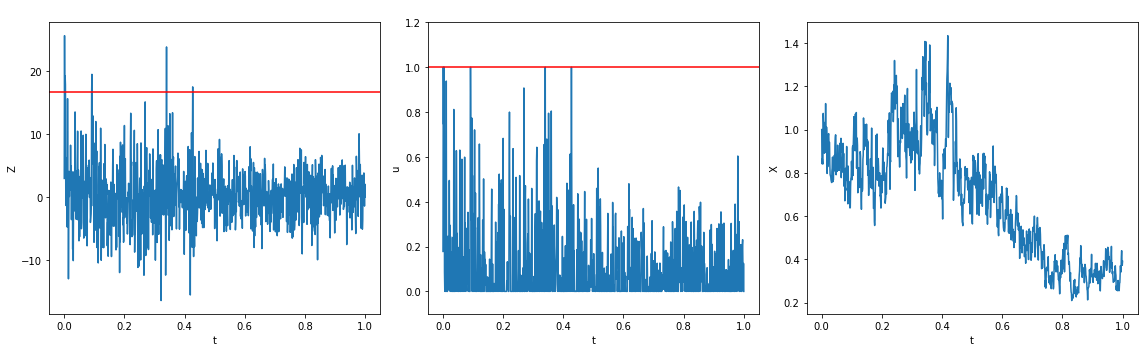}
    \caption{Simulation of a trajectory of $Z$ (left panel), $\widehat{u}$ (center panel) and $X$ (right panel) for the choice of a fractional kernel with Hurst parameter $H=0.2$ and parameters $\beta=0.5$, $\sigma=0.5$, $x=1$, $\eta=0.3$, $\gamma=1$, $\delta=5$, $\lambda=1$, $M=1$. The red lines are the thresholds $2\frac{M\delta \sigma}{\eta}$ (left panel) and $M$ (center panel). }
    \label{fig:simulation of adv}
\end{figure}

\section{Optimal execution}
\label{sec:4}
In this section, we introduce the optimal execution problem, a classical topic in mathematical finance concerned with the liquidation of large positions under market impact. We refer the interested reader to the books \cite{optimal_exec_cartea, Optimal_exec_Gueant} and the review \cite{optimal_exec_review} for further details on this rich topic.

Suppose that an agent who initially holds a quantity $Q_0>0$ of a given asset wishes to liquidate his position in a finite time horizon $T>0$. The agent controls the speed of trading $\nu$ representing the rate at which shares are sold (with the convention that $\nu_t < 0$ corresponds to selling). The aim is to find the optimal speed of trading such that the agent's terminal wealth is maximized while balancing execution costs and market impact.
\\
To model this problem, we introduce three stochastic processes. The process $Q_t$ is the inventory process taking account of the amount of stocks held by the agent, $S_t$ is the midprice and $X_t$ is the amount of cash held by the agent. Their dynamics are given by
\begin{align*}
    Q_t & = Q_0 + \int_0^t \nu_sds, \\
    S_t & = S_0 + \int_0^t h(\nu_s)ds + \sigma W_t, \\
    X_t & = X_0 - \int_0^t (S_s+k\nu_s)\nu_sds, \quad k > 0.
\end{align*}
The midprice dynamics incorporate two components: a stochastic term $\sigma W_t$, modeling random price fluctuations, and a permanent impact function $h(\nu_t)$ (increasing and with $h(0)=0$), which accounts for the effect of the agent’s trades on prices. The cash process accounts for the execution price $S_t$ and an additional impact term $k \nu_t$ which penalizes fast trading.
\\
The agent wants to find the optimal trading strategy $\nu$ such that
$$
\E[ X_T - \alpha Q_T^2 ]
$$
is maximized, that is, the agent aims to maximize his terminal wealth subject to a penalty if at time $T$ he has not liquidated all of his stocks ($\alpha>0$ is a risk-aversion parameter). A simple rewriting leads to the minimization of the following cost functional
$$
\E\left[ \int_0^T (S_t+k\nu_t)\nu_tdt + \alpha Q_T^2 \right].
$$
This formulation is the continuous counterpart of the Almgren-Chriss model, which, in many of its formulations, can be solved analytically by the Dynamic Programming principle and HJB equations, exploiting the Markovianity of the system (see \cite[Chapter 6]{optimal_exec_cartea}). Unfortunately, empirical evidence suggests that this assumption may be overly simplistic. In practice, markets do not react immediately to large trades as the price impact of a trade tends to decay over time. To capture this delayed and persistent response, several authors (for instance \cite{Gatheral_marketimpact}) have proposed models in which the impact of past trading activity affects current prices through a convolution kernel. This will also be our strategy.

Consider a reference probability space $(\Omega,\mathcal{F},\Prob)$ in which a two-dimensional Wiener process $W=(W^1,W^2)$ is defined. We start with the following equations for $Q$ and $S$, for $\sigma_1,\sigma_2 > 0$
\begin{equation}
\label{eq:optimal execution SVE in reference prob space}
    \begin{aligned}
        Q_t & = Q_0 + \sigma_1 W^1_t, \\
    S_t & = S_0 + \sigma_2 \int_0^t G(t-s)dW^2_s,
    \end{aligned}
\end{equation}
where $G:(0,T]\to\real$ is a decay kernel and, for technical reasons, unlike before, we add an arbitrarily small stochastic perturbation to the inventory process to account for execution uncertainty in a limit order book. Indeed, submitted orders may be only partially filled, leading to random deviations of the realized inventory from its deterministic trajectory. We define the function $r:[-M,0] \to \real^2$ as
$$
r(a) = \begin{bmatrix}
    \frac{a}{\sigma_1} \\
    \\
    \frac{h(a)}{\sigma_2}
\end{bmatrix}
$$
where $M>0$ is the maximum speed of trading and can be chosen arbitrarily large. Now, we fix $\nu \in \mathcal{A}$ and change the probability to $\Prob^\nu$ according to \eqref{eq:Girsanov change of probability} while introducing a new $\Prob^\nu$-Wiener process $W^\nu = (W^{1,\nu},W^{2,\nu})$ as prescribed by \eqref{eq:new bm under p^alpha}. Thanks to this change of probability, under $\Prob^\nu$, the SVE \eqref{eq:optimal execution SVE in reference prob space} becomes
\begin{equation}
    \label{eq:optimal execution SVE}
    \begin{aligned}
        Q_t & = Q_0 + \int_0^t \nu_sds + \sigma_1 W^{1,\nu}_t \\
    S_t & = S_0 + \int_0^t G(t-s)h(\nu_s)ds + \sigma_2 \int_0^t G(t-s)dW^{2,\nu}_s,
    \end{aligned}
\end{equation}
\begin{remark}
    Notice that the couple of equations in \eqref{eq:optimal execution SVE} can be rewritten in the form of \eqref{eq:SVE under P^alpha} by introducing the following matrix kernel
    \begin{equation*}
    K(s,t) = \begin{bmatrix}
        1 & 0 \\
        0 & G(t-s)
    \end{bmatrix}
\end{equation*}
\end{remark}
\noindent Exploiting the equation for the cash process $X$ (which remains unchanged in $\Prob^\nu$)
$$
X_t = X_0 - \int_0^t (S_s+k\nu_s)\nu_sds
$$
we are led to the minimization of the following cost functional
\begin{equation}
    \label{eq:optimal exec functional}
    J(\nu) = \E^\nu\left[ \int_0^T (S_t+k\nu_t)\nu_tdt + \alpha Q_T^2 \right]
\end{equation}
where $\E^\nu$ is the expectation under $\Prob^\nu$.

In the notation of Section \ref{sec:2}, the state process is $(Q,S)$, with $b\equiv0$, $\sigma=\mathrm{diag}(\sigma_1,\sigma_2)$ and $A=[-M,0]$, while the running and terminal costs are $f(t,(q,s),a)=(s+ka)a$ and $g(q,s)=\alpha q^2$. Since $|(s+ka)a|\le M|s|+kM^2$, Assumption \hyp{A.6} holds with $p=2$, the quadratic growth being due to the terminal penalty only; the remaining assumptions of Section \ref{sec:2} are satisfied, provided that the impact function $h$ is continuous and $G\in L^2(0,T)$. Moreover, the results of Section \ref{sec:2}, which are stated for maximization problems, apply to the minimization of \eqref{eq:optimal exec functional} by replacing $f$ and $g$ with $-f$ and $-g$: this amounts to replacing the supremum with an infimum in the definition of the Hamiltonian, while the BSDE keeps the same form, with terminal condition $g(Q_T,S_T)$. In this case, the Hamiltonian function takes the form
$$
H((q,s),(z_1,z_2))=H(s,z) = \inf_{a \in [-M,0]} \left\{ (s+ka)a + z_1\frac{a}{\sigma_1} + z_2 \frac{h(a)}{\sigma_2}\right\}
$$
If we choose a linear impact, namely $h(a)=\lambda a$ for some $\lambda > 0$, then we can find an explicit form, that is
\begin{equation}
    H(s,z) = \begin{dcases}
        0, & s+\frac{z_1}{\sigma_1} + \frac{\lambda z_2}{\sigma_2} \leq 0 \\
        -\frac{(s+\frac{z_1}{\sigma_1} + \frac{\lambda z_2}{\sigma_2})^2}{4k}, & 0 < s+\frac{z_1}{\sigma_1} + \frac{\lambda z_2}{\sigma_2} \leq 2kM \\[0.2cm]
        kM^2-M\left(s+\frac{z_1}{\sigma_1} + \frac{\lambda z_2}{\sigma_2}\right), & s+\frac{z_1}{\sigma_1} + \frac{\lambda z_2}{\sigma_2} > 2kM
    \end{dcases}
\end{equation}
where the explicit measurable minimizer $\widehat{\nu}(s,z)$ is given by
\begin{equation}
    \widehat{\nu}(s,z) = \begin{dcases}
        0,&s+\frac{z_1}{\sigma_1} + \frac{\lambda z_2}{\sigma_2} \leq 0 \\
        - \frac{s+\frac{z_1}{\sigma_1} + \frac{\lambda z_2}{\sigma_2}}{2k}, & 0 < s+\frac{z_1}{\sigma_1} + \frac{\lambda z_2}{\sigma_2} \leq 2kM \\[0.2cm]
        -M, & s+\frac{z_1}{\sigma_1} + \frac{\lambda z_2}{\sigma_2} > 2kM.
    \end{dcases}
\end{equation}
By solving the associated BSDE
\begin{equation}
\label{eq:bsde_optim_exec}
    \begin{dcases}
        -dY_t = H(S_t,Z_t)dt - Z_t dW_t, \quad t \in [0,T] \\
        Y_T = \alpha Q_T^2
    \end{dcases}
\end{equation}
and defining $\widehat{\nu}_t = \widehat{\nu}(S_t,Z_t)$, by Theorem \ref{thm:value function and bsde}, we can affirm that $\widehat\nu$ is an optimal control and $Y_0 = J(\widehat\nu) = \inf_{\nu \in \mathcal A} J(\nu)$.

\section{Mean field games}
\label{sec:5}
In this section, we develop mean field games for the stochastic Volterra equations of Section \ref{sec:2} in the weak formulation. We prove the existence of a solution of the MFG (Theorem \ref{thm:existence of fixed point}) and its uniqueness under a monotonicity condition of Lasry--Lions type (Theorem \ref{thm:fixed point uniqueness}). We then show that a solution of the MFG yields an approximate Nash equilibrium in distributed strategies for the associated $N$-player game (Theorem \ref{thm:approx-nash}), with an explicit rate of order $1/\sqrt N$ when the dependence on the population is Lipschitz through a moment (Proposition \ref{prop:rate nash}). The state process is in general neither a Markov process nor a semimartingale, the kernel may be singular and need not be of convolution type, and the diffusion coefficient need not be invertible. As in Section \ref{sec:2}, the best response to a given population law is characterized by the BSDE representation of the value, without any Markovian lifting.

Our approach builds on the probabilistic weak formulation of mean field games introduced by Carmona and Lacker \cite{Carmona_Lacker}: we follow their proof strategy, we use their results whenever they apply without changes, and we only prove what is specific to our setting. The fixed point argument of \cite{Carmona_Lacker} uses neither the Markov property of the state process, as observed in \cite[Section 5.2]{Carmona_Lacker}, nor its semimartingale property, but only two structural facts: (i) the state process is a fixed measurable functional of the driving noise, obtained as the unique strong solution of a reference, uncontrolled equation (their Assumption (S.2)); and (ii) the control and the population law enter through a Girsanov density built from a uniformly bounded, progressively measurable integrand. Both properties hold for SVEs: (i) is Theorem \ref{thm:SVE well-posedness}, complemented by the path continuity of Theorem \ref{thm:SVE continuous}, and (ii) is the boundedness of $r$. Identifying this minimal structure is what allows us to go beyond the It\^o setting of \cite{Carmona_Lacker}.

Our approach differs from \cite{Carmona_Lacker} in four respects. First, in \cite{Carmona_Lacker} the whole drift enters through the Girsanov density, with integrand $\sigma^{-1}b$, which requires the volatility to be invertible and $\sigma^{-1}b$ to be bounded. Under the structure condition of Section \ref{sec:2}, only the controlled part of the drift enters through the bounded function $r$, while the drift $b$ of the reference equation is only required to satisfy \hyp{A.1}--\hyp{A.2}, and the diffusion coefficient need not be invertible. Second, \cite{Carmona_Lacker} construct the $N$-player game with the closed-loop equilibrium control along each player's state, which is available because the nondegeneracy of the volatility ensures that the state generates the filtration of the noise. Since a Volterra process does not in general generate the filtration of its driving noise, we construct the $N$-player game on the reference probability space instead: the equilibrium strategies are functionals of each player's own noise, and the optimality step of the approximation argument reduces to the verification argument of Section \ref{sec:2}. Third, generalizing \cite[Proposition 6.1]{Carmona_Lacker}, we obtain the explicit rate $C/\sqrt N$ for the approximate Nash equilibrium under a Lipschitz dependence on the measure through a moment of the population. Finally, focusing on interactions through the law of the states, while \cite{Carmona_Lacker} also allow for interactions through the controls, we formulate the continuity requirements in the measure argument with respect to the Wasserstein distance $\mathcal W_1$ on $\mathcal P_1(\mathcal C)$, rather than with respect to the weighted topologies $\tau_\psi(\mathcal C)$ of \cite{Carmona_Lacker}, which are in general neither separable nor metrizable. This choice covers the interactions through moments of the population arising in applications, it is easy to check in practice, and it entails no loss on the set $\mathcal Q$ in which the fixed point is sought, since all these topologies coincide there (Lemma \ref{lemma:topologies on Q}).

\subsection{Formulation of the MFG}
\label{subsec:5.1}
We place ourselves again in the setting of Section \ref{sec:2}: $W$ is a standard Wiener process in $\real^d$ on $(\Omega,\mathcal F,\Prob)$, $(\mathcal F_t)_{t\in[0,T]}$ is its augmented natural filtration and $X$ is the solution to the SVE \eqref{eq:SVE}. Following the same idea used to introduce the control via a Girsanov change of measure, as described in Section \ref{sec:2}, we now incorporate the mean field interaction by introducing, alongside the control process, a probability measure $\mu$ on the space of continuous functions. In what follows, we denote by $\mathcal{C} := C([0,T];\mathbb{R}^n)$ the space of $\mathbb{R}^n$-valued continuous functions, endowed with the supremum norm $\|y\|_\infty:=\sup_{t\in[0,T]}|y_t|$, and by $\mathcal{P}(\mathcal{C})$ the space of probability measures on $\mathcal{C}$. For $p\geq1$, we denote by
$$
\mathcal P_p(\mathcal C):=\Big\{\mu\in\mathcal P(\mathcal C):\int_{\mathcal C}\|y\|_\infty^p\,\mu(dy)<\infty\Big\}
$$
the set of probability measures with finite $p$-th moment, endowed with the Wasserstein distance
$$
\mathcal W_p(\mu,\nu):=\Big(\inf_{\kappa\in\Pi(\mu,\nu)}\int_{\mathcal C\times\mathcal C}\|y-y'\|_\infty^p\,\kappa(dy,dy')\Big)^{1/p},
$$
where $\Pi(\mu,\nu)$ is the set of probability measures on $\mathcal C\times\mathcal C$ with marginals $\mu$ and $\nu$. Before proceeding further, we need the following additional assumption on the kernel in order to have the continuity of the trajectories of $X$.
\begin{hypotheses}
    \hypitem[H\"older regularity of the kernel]{A.7} $K$ satisfies \eqref{eq:holder kernel}.
\end{hypotheses}
\noindent Under \hyp{A.1}--\hyp{A.3} and \hyp{A.7}, by Theorem \ref{thm:SVE continuous} we can and do take $X$ with continuous trajectories, so that $X$ can be regarded as a random variable with values in $\mathcal C$, and $\E[\sup_{t\in[0,T]}|X_t|^q]<\infty$ for every $q\geq1$.

\noindent Now, we introduce a jointly Borel measurable function
$$
r:[0,T]\times \real^n\times \mathcal{P}_1(\mathcal{C})  \times A \to \real^d
$$
and we suppose that
\begin{hypotheses}
    \hypitem[Compact convex control set]{A.8} $A \subset \real^k$ is compact and convex;
    \hypitem[Bounded Girsanov integrand]{A.9} $|r(t,x,\mu,a)| \leq C_r$ for every $t \in [0,T]$, $x \in \real^n$, $\mu \in \mathcal P_1(\mathcal C)$, $a \in A$;
    \hypitem[Continuity of $r$ in the control]{A.10} $a \mapsto r(t,x,\mu,a)$ is continuous for every $t \in [0,T]$, $x \in \real^n$, $\mu \in \mathcal P_1(\mathcal C)$.
\end{hypotheses}
For any $\alpha\in\mathcal{A}, \mu \in \mathcal P_1(\mathcal C)$, we consider the following change of probability
\begin{align*}
    L^{\alpha,\mu}_t & = \exp\left\{ \int_0^t r(s,X_s,\mu,\alpha_s)dW_s - \frac{1}{2}\int_0^t |r(s,X_s,\mu,\alpha_s)|^2ds \right\} \\[0.02cm]
    \rm{d}\Prob^{\alpha,\mu} & = L_T^{\alpha,\mu}\, \rm{d}\Prob.
\end{align*}
By Girsanov's theorem,  the process
$$
W^{\alpha,\mu}_t = W_t - \int_0^t r(s,X_s,\mu,\alpha_s)ds
$$
is a Brownian motion under $\Prob^{\alpha,\mu}$.
\\
The dynamics of $X$ under $\Prob^{\alpha,\mu}$ become
\begin{equation}
    X_t= x + \int_0^t K(s,t)[b(s,X_s) + \sigma(s,X_s)r(s,X_s,\mu,\alpha_s)]ds + \int_0^tK(s,t)\sigma(s,X_s)dW_s^{\alpha,\mu}
\end{equation}
Keeping in mind that $\mu$, for the time being, is thought of as fixed, we set up the following control problem in weak formulation to compute the best-response to $\mu$
\begin{equation}
    \begin{aligned}
        J^\mu(\alpha) & = \E^{\alpha,\mu}\left[ \int_0^T f(s,X_s,\mu,\alpha_s)ds + g(X_T,\mu) \right], \\[0.02cm]
        v_0^\mu & = \sup_{\alpha \in \mathcal{A}} J^\mu(\alpha)
    \end{aligned}
\end{equation}
where $\E^{\alpha,\mu}$ denotes the expectation under $\Prob^{\alpha,\mu}$ and $f:[0,T]\times \real^n\times \mathcal P_1(\mathcal C) \times  A \to \real$ and $g:\real^n \times \mathcal P_1(\mathcal C) \to \real$ are measurable functions satisfying
\begin{hypotheses}
    \hypitem[Multiplicative growth]{A.11} $|f(t,x,\mu,a)| + |g(x,\mu)| \leq C_{f,g}(1+|x|)\Big(1+\displaystyle\int_{\mathcal C}\|y\|_\infty\,\mu(dy)\Big)$ for every $t \in [0,T]$, $x \in \real^n$, $\mu \in \mathcal{P}_1(\mathcal{C})$, $a \in A$;
    \hypitem[Continuity of $f$ in the control]{A.12} $a \mapsto f(t,x,\mu,a)$ is continuous for every $t \in [0,T]$, $x \in \real^n$, $\mu \in \mathcal P_1(\mathcal C)$.
\end{hypotheses}
\begin{remark}
\label{rmk:assumptions MFG}
    Assumptions \hyp{A.8}--\hyp{A.12} are the mean field counterparts of \hyp{A.4}--\hyp{A.6}: for every fixed $\mu\in\mathcal P_1(\mathcal C)$, they imply \hyp{A.4}--\hyp{A.6} (the last one with $p=1$) for $r(\cdot,\cdot,\mu,\cdot)$, $f(\cdot,\cdot,\mu,\cdot)$ and $g(\cdot,\mu)$. The only new requirement is the convexity of $A$ in \hyp{A.8} which, as in \cite[Assumption (S.1)]{Carmona_Lacker}, is needed for the fixed point argument of Section \ref{subsec:5.2}.
\end{remark}
Building on the theory developed so far, we define the Hamiltonian $H:[0,T]\times \real^n \times \mathcal P_1(\mathcal C)\times  \real^d \to \real$ as
\begin{equation}
    H(t,x,\mu,z) = \sup_{a \in A} [ f(t,x,\mu,a) + z\cdot r(t,x,\mu,a) ]
\end{equation}
and consider the following BSDE under $\Prob$
\begin{equation}
\label{eq:bsde_MFG}
    \begin{dcases}
        -dY^\mu_t = H(t,X_t,\mu,Z_t^\mu)dt - Z_t^\mu dW_t, \quad t \in [0,T] \\
        Y_T^\mu = g(X_T,\mu).
    \end{dcases}
\end{equation}
Having $\mu$ as fixed, the former is a control problem of the type we have solved in Section \ref{sec:2}, thus we can state the following.
\begin{proposition}
\label{thm:value function and bsde for MFG}
    Assume that \hyp{A.1}--\hyp{A.3}, \hyp{A.7}--\hyp{A.12} hold. Then, there exists a measurable function $\widehat{\alpha}:[0,T]\times \real^n \times \mathcal P_1(\mathcal C)\times \real^d \to A$ such that
$$
H(t,x,\mu,z) = f(t,x,\mu,\widehat{\alpha}(t,x,\mu,z)) + z \cdot r(t,x,\mu,\widehat{\alpha}(t,x,\mu,z))
$$
Moreover, $Y^\mu_0 = v_0^\mu$ and $\widehat{\alpha}_t^\mu := \widehat{\alpha}(t,X_t,\mu,Z_t^\mu)$ is an optimal control for $J^\mu$.
\end{proposition}
\begin{proof}
    Since $f$ and $r$ are measurable in $(t,x,\mu,a)$ and continuous in $a$ by \hyp{A.10} and \hyp{A.12}, and $A$ is compact by \hyp{A.8}, the arguments of Lemma \ref{lemma:well-posedness of bsde}(i)--(iii) apply verbatim with $(t,x)$ replaced by $(t,x,\mu)$, and yield a measurable maximizer $\widehat\alpha$ as in the statement. Moreover, for fixed $\mu\in\mathcal P_1(\mathcal C)$, Assumptions \hyp{A.8}--\hyp{A.12} yield \hyp{A.4}--\hyp{A.6} for $r(\cdot,\cdot,\mu,\cdot)$, $f(\cdot,\cdot,\mu,\cdot)$ and $g(\cdot,\mu)$, with constant $C_{f,g}\big(1+\int_{\mathcal C}\|y\|_\infty\,\mu(dy)\big)$ in \hyp{A.6}. Since $\widehat\alpha(\cdot,\cdot,\mu,\cdot)$ satisfies \eqref{eq:maximizer} for the Hamiltonian $H(\cdot,\cdot,\mu,\cdot)$, the rest follows from Theorem \ref{thm:value function and bsde}.
\end{proof}

\subsection{Fixed point}
\label{subsec:5.2}
This section follows the approach of \cite[Section 7]{Carmona_Lacker}, adapted to our setting. We refer the reader to the original paper for the proofs that carry over without significant changes. Before entering into the technical construction, it is worth summarizing the underlying idea in words. A representative agent takes as given a candidate population law $\mu \in \mathcal P_1(\mathcal C)$ and, treating it as an exogenous parameter, computes her best response by solving the control problem of Section \ref{subsec:5.1}, obtaining an optimal control $\widehat\alpha^\mu$ and, along with it, the actual law of the state process she generates by playing that best response. A solution of the MFG is a law $\mu$ that is consistent with this procedure, i.e.\ a law which, once taken as the population's belief, induces (through the best response) a state process whose own law is again $\mu$: this is precisely a fixed point of the set-valued map $\mu \mapsto \phi(\mu,\mathbb A(\mu))$ defined below.
\\
For every $t \in [0,T], x \in \real^n, \mu \in \mathcal P_1(\mathcal C), z \in \real^d$ let us define the following set of maximizers of $H$
\begin{align*}
    A(t,x,\mu,z) := \{ a \in A: H(t,x,\mu,z) = f(t,x,\mu,a) + z \cdot r(t,x,\mu,a) \}
\end{align*}
and suppose that
\begin{hypotheses}
    \hypitem[Convexity of the maximizers]{C} $A(t,x,\mu,z)$ is convex for every $(t,x,\mu,z)$.
\end{hypotheses}
We define the set-valued map $\mathbb A$ which to each probability measure $\mu \in \mathcal P_1(\mathcal C)$ associates the optimal controls maximizing the Hamiltonian, more precisely
\begin{align*}
    \mathbb A: & \mathcal P_1(\mathcal C) \to 2^{\mathcal{A}} \\
    & \mu \mapsto \{ \alpha \in \mathcal{A}: \alpha_t \in A(t,X_t,\mu,Z^\mu_t) \quad dt \otimes \Prob\text{-a.e.} \}.
\end{align*}
Next, we define the map
\begin{align*}
    \phi: & \mathcal P_1(\mathcal C) \times \mathcal{A} \to \mathcal P_1(\mathcal C) \\
    & (\mu,\alpha) \mapsto \mathscr{L}_{\Prob^{\alpha,\mu}}(X)
\end{align*}
where with $\mathscr{L}_{\Prob^{\alpha,\mu}}(X)$ we denote the law of the process $X$ in the space of continuous functions under the probability $\Prob^{\alpha,\mu}$. The objective is to identify a probability measure $\mu \in \mathcal P_1(\mathcal C)$ for which there exists an optimal control $\alpha \in \mathbb{A}(\mu)$ satisfying $\mu = \phi(\mu,\alpha)$; that is, we look for a fixed point of the set-valued map
\begin{align*}
    \Phi: & \mathcal P_1(\mathcal C)  \to 2^{\mathcal P_1(\mathcal C)} \\
    & \mu \mapsto \phi(\mu,\mathbb A(\mu)) = \{ \phi(\mu,\alpha): \alpha \in \mathbb A(\mu) \} .
\end{align*}
In order to prove the existence of a fixed point, Carmona and Lacker used the following extension of Kakutani's theorem
\begin{theorem}[{\cite[Proposition 7.4]{Carmona_Lacker}}]
\label{thm:kakutani extension carmona lacker}
Let $\mathcal K$ be a compact convex metrizable subset of a locally convex topological vector space, and let $E$ be a normed vector space. Suppose $\Gamma: \mathcal K \to 2^E$ is upper hemicontinuous and has closed and convex values, and suppose $\chi: \mathcal K\times E \to \mathcal K$ is continuous. Then there exists $x \in \mathcal K$ such that $x \in \chi(x,\Gamma(x)) := \{\chi(x,y) : y \in \Gamma(x)\}$.
\end{theorem}
We wish to apply the previous theorem, in our context, with the following:
\begin{itemize}
    \item $\mathcal K$ is the following subset of $\mathcal{P}(\mathcal{C})$
    \begin{align*}
        \mathcal{Q} := & \bigg\{ \mu \in \mathcal{P}(\mathcal{C}) : \mu \sim \mathscr{L}_{\Prob}(X), \\
        & \int_\C \left(\frac{d\mu}{d\mathscr{L}_{\Prob}(X)}\right)^2d\mathscr{L}_{\Prob}(X) \leq M_{\mathcal Q}, \int_\C     \left(\frac{d\mathscr{L}_{\Prob}(X)}{d\mu}\right)d\mathscr{L}_{\Prob}(X) \leq M_{\mathcal Q} \bigg\}
    \end{align*}
    where $M_{\mathcal Q}:=e^{TC_r^2}$;
        \item $E$ is the normed space of (equivalence classes of $dt\otimes\Prob$-a.e.\ equal) $\mathbb{F}$-progressive $\real^k$-valued processes $\alpha$ such that
    $$
    \norm{\alpha}_{\mathcal{A}} := \E\left[ \int_0^T \norm{\alpha_t}_Adt \right]<\infty,
    $$
    where $\norm{\cdot}_A$ is a norm on $\real^k$; by \hyp{A.8}, $\mathcal A$ is a convex subset of $E$;
    \item $\Gamma$ is the set-valued map $\mathbb{A}:\mathcal{Q}\to 2^\mathcal{A}$ ;
    \item $\chi$ is the function $\phi:\mathcal{Q}\times \mathcal{A} \to \mathcal{Q}$.
\end{itemize}
\begin{remark}
\label{rmk:constant M}
    The constant $M_{\mathcal Q}$ is chosen so that $\phi$ takes values in $\mathcal Q$. Fix $(\mu,\alpha)\in\mathcal P_1(\mathcal C)\times\mathcal A$. Since $\Prob^{\alpha,\mu}\sim\Prob$, the law $\phi(\mu,\alpha)$ is equivalent to $\mathscr L_\Prob(X)$, and its density $\rho:=d\phi(\mu,\alpha)/d\mathscr L_\Prob(X)$ satisfies $\rho(X)=\E[L^{\alpha,\mu}_T\,|\,X]$ $\Prob$-a.s.  Moreover, arguing as in Remark \ref{rmk:integrability under P^alpha}, Assumption \hyp{A.9} gives $\E[(L^{\alpha,\mu}_T)^q]\le e^{q(q-1)TC_r^2/2}$ for every $q\in\real$ with $|q|\geq1$. Hence, by the conditional Jensen inequality applied to the convex functions $y\mapsto y^2$ and $y\mapsto y^{-1}$ on $(0,\infty)$,
    $$
    \int_{\mathcal C}\rho^2\,d\mathscr L_\Prob(X)\le\E\big[(L^{\alpha,\mu}_T)^2\big]\le e^{TC_r^2},\qquad
    \int_{\mathcal C}\rho^{-1}\,d\mathscr L_\Prob(X)\le\E\big[(L^{\alpha,\mu}_T)^{-1}\big]\le e^{TC_r^2},
    $$
    where we used that $q(q-1)/2=1$ both for $q=2$ and for $q=-1$. Since these bounds do not depend on $(\mu,\alpha)$, we conclude that $\phi(\mu,\alpha)\in\mathcal Q$.
\end{remark}
We endow $\mathcal Q$ with the topology of weak convergence of probability measures. By Lemma \ref{lemma:topologies on Q} below, on $\mathcal Q$ this topology coincides with the weighted topology $\tau_\psi(\mathcal C)$ used in \cite{Carmona_Lacker} and with the one induced by the Wasserstein distance, so that this choice entails no loss of generality. To apply Theorem \ref{thm:kakutani extension carmona lacker}, we need to check
\begin{enumerate}
    \item $\mathcal{Q}$ is compact, convex, metrizable;
    \item $\mathbb A$ is upper hemicontinuous with closed and convex values;
    \item $\phi$ is continuous.
\end{enumerate}

\noindent Before verifying these properties, we recall the topologies used in \cite{Carmona_Lacker}. Given a measurable $\psi:\mathcal C\to[1,\infty)$, let $\mathcal P_\psi(\mathcal C):=\{\mu\in\mathcal P(\mathcal C):\int\psi\,d\mu<\infty\}$ and let $B_\psi(\mathcal C)$ be the space of measurable functions $\varphi:\mathcal C\to\real$ with $|\varphi|\le c\,\psi$ for some $c>0$. The topology $\tau_\psi(\mathcal C)$ is the weakest topology on $\mathcal P_\psi(\mathcal C)$ making the maps $\mu\mapsto\int\varphi\,d\mu$ continuous for every $\varphi\in B_\psi(\mathcal C)$; for $\psi\equiv1$ we write $\tau_1(\mathcal C)$, which is the topology generated by the bounded measurable functions. Since bounded continuous functions are bounded and measurable, and bounded measurable functions belong to $B_\psi(\mathcal C)$, the topology of weak convergence is coarser than $\tau_1(\mathcal C)$, which in turn is coarser than $\tau_\psi(\mathcal C)$ on $\mathcal P_\psi(\mathcal C)$.

\begin{lemma}
\label{lemma:topologies on Q}
Let $p\geq 1$ and $\psi_p(y):=1+\|y\|_\infty^p$. Then:
\begin{itemize}
    \item[(i)] for every $\mu \in \mathcal Q$,
    $$
    \int_{\mathcal C}\|y\|_\infty^p\,\mu(dy)\le \sqrt{M_{\mathcal Q}}\,\E\big[\|X\|_\infty^{2p}\big]^{1/2}<\infty;
    $$
    in particular, $\mathcal Q\subset\mathcal P_{\psi_p}(\mathcal C)$;
    \item[(ii)] $\mathcal Q$ is convex, compact and metrizable with respect to $\tau_1(\mathcal C)$;
    \item[(iii)] on $\mathcal Q$, the topology of weak convergence, $\tau_1(\mathcal C)$ and $\tau_{\psi_p}(\mathcal C)$ coincide with the topology induced by the Wasserstein distance $\mathcal W_p$.
\end{itemize}
\end{lemma}

\begin{proof}
Write $\lambda:=\mathscr L_\Prob(X)$ and, for $\mu\in\mathcal Q$, $\rho_\mu:=d\mu/d\lambda$, so that $\int\rho_\mu^2\,d\lambda\le M_{\mathcal Q}$.

\smallskip
\noindent\textit{(i)} For $\mu\in\mathcal Q$, the Cauchy--Schwarz inequality gives
$$
\int_{\mathcal C}\|y\|_\infty^p\,\mu(dy)=\int_{\mathcal C}\|y\|_\infty^p\,\rho_\mu\,d\lambda\le\Big(\int_{\mathcal C}\rho_\mu^2\,d\lambda\Big)^{1/2}\Big(\int_{\mathcal C}\|y\|_\infty^{2p}\,\lambda(dy)\Big)^{1/2}\le\sqrt{M_{\mathcal Q}}\,\E\big[\|X\|_\infty^{2p}\big]^{1/2},
$$
which is finite by Theorem \ref{thm:SVE continuous}. In particular, $\mathcal Q\subset\mathcal P_{\psi_p}(\mathcal C)$.

\smallskip
\noindent\textit{(ii)} By (i), $\mathcal Q$ coincides with the set defined in \cite[(7.6)]{Carmona_Lacker} with $\psi=\psi_p$. Moreover, $\int\psi_p^2\,d\lambda\le 2\big(1+\E[\|X\|_\infty^{2p}]\big)<\infty$, which is the integrability of $\psi$ required in \cite[Assumption (S.2)]{Carmona_Lacker}. Therefore \cite[Proposition 7.8]{Carmona_Lacker}, whose proof does not depend on the specific value of $M_{\mathcal Q}$, applies: $\mathcal Q$ is convex, compact and metrizable with respect to $\tau_1(\mathcal C)$, and $\tau_1(\mathcal C)$ and $\tau_{\psi_p}(\mathcal C)$ coincide on $\mathcal Q$.

\smallskip
\noindent\textit{(iii)} The coincidence of $\tau_1(\mathcal C)$ and $\tau_{\psi_p}(\mathcal C)$ on $\mathcal Q$ has been obtained in (ii), and we first show that the topology of weak convergence coincides with them. Consider the identity map from $(\mathcal Q,\tau_1(\mathcal C))$ to $\mathcal Q$ endowed with the topology of weak convergence. It is continuous, since the weak topology is coarser than $\tau_1(\mathcal C)$, and its domain is compact by (ii). Its codomain is Hausdorff, because bounded continuous functions characterize probability measures on the metric space $\mathcal C$ by \cite[Theorem 1.2]{Billingsley}. Since a continuous bijection from a compact space onto a Hausdorff space is a homeomorphism \cite[Theorem 26.6]{Munkres}, the two topologies coincide on $\mathcal Q$.

It remains to compare this common topology with the one induced by $\mathcal W_p$. By (i), $\mathcal Q\subset\mathcal P_p(\mathcal C)$, so that $\mathcal W_p$ is a distance on $\mathcal Q$, and the common topology above is metrizable by (ii). Since two metrizable topologies with the same convergent sequences and the same limits have the same closed sets, it suffices to show that, for $(\mu_n)_{n}\subset\mathcal Q$ and $\mu\in\mathcal Q$, $\mu_n\to\mu$ in $\tau_{\psi_p}(\mathcal C)$ if and only if $\mathcal W_p(\mu_n,\mu)\to0$. Recall that $\mathcal W_p(\mu_n,\mu)\to0$ if and only if $\mu_n\to\mu$ weakly and $\int\|y\|_\infty^p\,d\mu_n\to\int\|y\|_\infty^p\,d\mu$ (see \cite[Theorem 7.12]{Villani}). If $\mu_n\to\mu$ in $\tau_{\psi_p}(\mathcal C)$, both conditions hold, since bounded continuous functions and $y\mapsto\|y\|_\infty^p$ belong to $B_{\psi_p}(\mathcal C)$. Conversely, if $\mathcal W_p(\mu_n,\mu)\to0$, then $\mu_n\to\mu$ weakly, hence in $\tau_{\psi_p}(\mathcal C)$ by the first part of the proof of (iii).
\end{proof}

In view of Lemma \ref{lemma:topologies on Q}, in what follows we simply speak of convergence in $\mathcal Q$: a sequence in $\mathcal Q$ converges in the weak topology if and only if it converges in $\tau_1(\mathcal C)$, in $\tau_{\psi_p}(\mathcal C)$, or in $\mathcal W_p$, for any $p\geq1$. In particular, continuity of maps defined on $\mathcal Q$ may be checked with respect to $\mathcal W_1$, as in Assumption \hyp{E} below, or with respect to the total variation distance, which is finer than $\tau_1(\mathcal C)$, as will be the case in the proof of Lemma \ref{lemma:continuity of phi}. Moreover, by Lemma \ref{lemma:topologies on Q}(ii)--(iii), $\mathcal Q$ endowed with this topology is convex, compact and metrizable and, since this topology coincides with $\tau_{\psi_1}(\mathcal C)$, $\mathcal Q$ can be regarded as a subset of the dual space of $B_{\psi_1}(\mathcal C)$ endowed with its weak* topology, which is locally convex, as in the proof of \cite[Theorem 3.5]{Carmona_Lacker}. Hence requirement 1 above is fulfilled.

To prove the required properties of the map $\mathbb A$, we need an additional continuity assumption in the measure argument. We denote by
$$
\mathcal P_X:=\big\{\mu\in\mathcal P_1(\mathcal C):\ \mu\sim\mathscr L_\Prob(X)\big\}
$$
the set of probability measures with finite first moment which are equivalent to the law of $X$ under $\Prob$. Notice that $\mathcal Q\subset\mathcal P_X$ by Lemma \ref{lemma:topologies on Q}(i).
\begin{hypotheses}
    \hypitem[Continuity in the measure]{E} For every $(t,x)\in[0,T]\times\real^n$, the maps
    \begin{align*}
        \mathcal{P}_1(\mathcal{C}) \times A & \ni (\mu,a) \mapsto r(t,x,\mu,a), \\
        \mathcal{P}_1(\mathcal{C}) \times A & \ni (\mu,a) \mapsto f(t,x,\mu,a), \\
        \mathcal{P}_1(\mathcal{C}) & \ni \mu \mapsto g(x,\mu)
    \end{align*}
    are continuous at every point of $\mathcal P_X\times A$ (resp.\ of $\mathcal P_X$), where $\mathcal{P}_1(\mathcal{C})$ is endowed with the distance $\mathcal W_1$.
\end{hypotheses}

\begin{lemma}
\label{lemma:continuity of H(t,x,mu,z) and A(t,z,mu,z)}
    For each $(t,x) \in [0,T]\times \real^n$, the function $\mathcal{Q}\times \real^d \ni (\mu,z) \mapsto H(t,x,\mu,z) \in \real$ is continuous, and the set-valued map $\mathcal{Q}\times \real^d \ni (\mu,z) \mapsto A(t,x,\mu,z)$ is upper hemicontinuous.
\end{lemma}
\begin{proof}
By Lemma \ref{lemma:topologies on Q}(i), $\mathcal Q\subset\mathcal P_X$ and, by Lemma \ref{lemma:topologies on Q}(iii) with $p=1$, the topology of $\mathcal Q$ is induced by $\mathcal W_1$. Hence, by Assumption \hyp{E}, for each $(t,x)$ the maps $(\mu,a)\mapsto f(t,x,\mu,a)$ and $(\mu,a)\mapsto r(t,x,\mu,a)$ are continuous on $\mathcal Q\times A$, which is a compact metrizable space by \hyp{A.8} and Lemma \ref{lemma:topologies on Q}(ii)--(iii). Hence $(\mu,z,a)\mapsto f(t,x,\mu,a)+z\cdot r(t,x,\mu,a)$ is continuous on $\mathcal Q\times\real^d\times A$, and the claim follows from Berge's theorem.
\end{proof}

\begin{lemma}
\label{lemma: conntinuity of Z^mu}
    Suppose $\mu^n \to \mu$ in $\mathcal{Q}$, then
    $$
    \E\left[ \int_0^T |Z^{\mu^n}_t-Z^\mu_t|^2dt \right] \to 0
    $$
\end{lemma}
\begin{proof}
By Lemma \ref{lemma:well-posedness of bsde}(i), applied for each fixed measure, the drivers $z\mapsto H(t,X_t,\mu^n,z)$ and $z\mapsto H(t,X_t,\mu,z)$ are Lipschitz continuous with the same constant $C_r$, uniformly in $n$. Hence, by standard stability estimates for BSDEs (see, for instance, \cite{BSDE_stability}), it suffices to show that
$$
\E\big[|g(X_T,\mu^n)-g(X_T,\mu)|^2\big]\to0,\qquad \E\left[\int_0^T|H(t,X_t,\mu^n,Z^\mu_t)-H(t,X_t,\mu,Z^\mu_t)|^2dt\right]\to0 .
$$
Both limits follow from the dominated convergence theorem, the key point being a growth bound on the coefficients which is uniform over $\mathcal Q$. Set
$$
S_{\mathcal Q}:=\sup_{\nu\in\mathcal Q}\int_{\mathcal C}\|y\|_\infty\,\nu(dy)\le\sqrt{M_{\mathcal Q}}\,\E\big[\|X\|_\infty^2\big]^{1/2}<\infty,
$$
where the inequality is Lemma \ref{lemma:topologies on Q}(i) with $p=1$. Then \hyp{A.11} gives, for every $\nu\in\mathcal Q$, $t\in[0,T]$, $x\in\real^n$ and $a\in A$,
\begin{equation}
\label{eq:uniform bound on Q}
|f(t,x,\nu,a)|+|g(x,\nu)|\le C_{f,g}(1+S_{\mathcal Q})(1+|x|),
\end{equation}
with a constant which does not depend on $\nu$.

We start with the terminal condition. Since $\mu^n\to\mu$ in $\mathcal Q$, we have $\mathcal W_1(\mu^n,\mu)\to0$ by Lemma \ref{lemma:topologies on Q}(iii), and $\mu\in\mathcal Q\subset\mathcal P_X$. Hence, by \hyp{E}, $g(X_T,\mu^n)\to g(X_T,\mu)$ almost surely. Moreover, applying \eqref{eq:uniform bound on Q} with $\nu=\mu^n$ and $\nu=\mu$, we get, for every $n$,
$$
|g(X_T,\mu^n)-g(X_T,\mu)|^2\le C(1+S_{\mathcal Q})^2\big(1+|X_T|^2\big),
$$
where the right-hand side does not depend on $n$ and is integrable by Theorem \ref{thm:SVE well-posedness}. The dominated convergence theorem yields the first limit.

The second limit is obtained in the same way. By Lemma \ref{lemma:continuity of H(t,x,mu,z) and A(t,z,mu,z)}, $H(t,X_t,\mu^n,Z^\mu_t)\to H(t,X_t,\mu,Z^\mu_t)$ pointwise on $[0,T]\times\Omega$. Moreover, by the definition of $H$, \hyp{A.9} and \eqref{eq:uniform bound on Q}, we have $|H(t,x,\nu,z)|\le C_{f,g}(1+S_{\mathcal Q})(1+|x|)+C_r|z|$ for every $\nu\in\mathcal Q$, so that
$$
|H(t,X_t,\mu^n,Z^\mu_t)-H(t,X_t,\mu,Z^\mu_t)|^2\le C\big(1+|X_t|^2+|Z^\mu_t|^2\big),
$$
with $C$ independent of $n$. The right-hand side belongs to $L^1(dt\otimes\Prob)$, since $\sup_{t\in[0,T]}\E[|X_t|^2]<\infty$ and $Z^\mu\in\mathbb H^2([0,T];\real^d)$, and the dominated convergence theorem yields the second limit.
\end{proof}
\begin{lemma}
\label{lemma:mathbb A hemicontinuous}
    $\mathbb A:\mathcal{Q}\to 2^\mathcal{A}$ is upper hemicontinuous and has closed and convex values.
\end{lemma}
\begin{proof}
    Convexity and closedness follow from \hyp{C} and Lemma \ref{lemma:continuity of H(t,x,mu,z) and A(t,z,mu,z)}. The upper hemicontinuity is proved in \cite[Lemma 7.11]{Carmona_Lacker} thanks to Lemma \ref{lemma:continuity of H(t,x,mu,z) and A(t,z,mu,z)} and Lemma \ref{lemma: conntinuity of Z^mu}.
\end{proof}
\begin{lemma}
\label{lemma:continuity of phi}
The map $\phi:\mathcal Q\times\mathcal A\to\mathcal Q$ is continuous, where $\mathcal A$ is endowed with the norm $\norm{\cdot}_{\mathcal A}$.
\end{lemma}
\begin{proof}
Let $(\mu^n,\alpha^n)\to(\mu,\alpha)$ in $\mathcal Q\times\mathcal A$. The boundedness of $r$ gives
$$
\mathcal H\big(\Prob^{\alpha,\mu}\,|\,\Prob^{\alpha^n,\mu^n}\big)=\frac12\,\E^{\alpha,\mu}\left[\int_0^T\big|r(t,X_t,\mu^n,\alpha^n_t)-r(t,X_t,\mu,\alpha_t)\big|^2dt\right],
$$
where $\mathcal H(\cdot\,|\,\cdot)$ denotes the relative entropy. Since $\alpha^n\to\alpha$ in $dt\otimes\Prob$-measure, hence in $dt\otimes\Prob^{\alpha,\mu}$-measure (as $\Prob^{\alpha,\mu}\sim\Prob$), Assumption \hyp{E} and Lemma \ref{lemma:topologies on Q} imply that the integrand converges to zero in measure, and the dominated convergence theorem yields $\mathcal H(\Prob^{\alpha,\mu}|\Prob^{\alpha^n,\mu^n})\to0$. By Pinsker's inequality, $\Prob^{\alpha^n,\mu^n}\to\Prob^{\alpha,\mu}$ in total variation, and therefore $\phi(\mu^n,\alpha^n)=\mathscr L_{\Prob^{\alpha^n,\mu^n}}(X)\to\mathscr L_{\Prob^{\alpha,\mu}}(X)=\phi(\mu,\alpha)$ in total variation, hence in $\mathcal{Q}$.
\end{proof}
\noindent We can now state the main result.
\begin{theorem}
\label{thm:existence of fixed point}
    Assume \hyp{A.1}--\hyp{A.3}, \hyp{A.7}--\hyp{A.12}, \hyp{C} and \hyp{E} hold. Then, there exists a fixed point for the set-valued map $\mathcal{Q} \ni \mu \mapsto \Phi(\mu) = \phi(\mu,\mathbb{A}(\mu)) \in 2^\mathcal{Q}$.
\end{theorem}
\begin{proof}
    The result follows from Theorem \ref{thm:kakutani extension carmona lacker}, applied with $\mathcal K=\mathcal Q$, with $E$ the normed space introduced above, $\Gamma=\mathbb A$ and $\chi=\phi$; here, $\chi$ is only needed on $\mathcal K\times\mathcal A$, the set $\mathcal A$ being a convex subset of $E$ which contains the values of $\Gamma$. We collect the properties established above, where $\mathcal Q$ is endowed with the topology of Lemma \ref{lemma:topologies on Q}. The set $\mathcal Q$ is a compact, convex and metrizable subset of a locally convex space, by Lemma \ref{lemma:topologies on Q} and the discussion following it. The map $\phi$ takes values in $\mathcal Q$ by Remark \ref{rmk:constant M}, and it is continuous on $\mathcal Q\times\mathcal A$ by Lemma \ref{lemma:continuity of phi}. The set-valued map $\mathbb A$ is upper hemicontinuous with closed and convex values by Lemma \ref{lemma:mathbb A hemicontinuous}, and its values are nonempty: for every $\mu\in\mathcal Q$, the process $\widehat\alpha(t,X_t,\mu,Z^\mu_t)$, with $\widehat\alpha$ given by Proposition \ref{thm:value function and bsde for MFG}, belongs to $\mathbb A(\mu)$. Hence, Theorem \ref{thm:kakutani extension carmona lacker} yields $\mu\in\mathcal Q$ and $\alpha\in\mathbb A(\mu)$ such that $\mu=\phi(\mu,\alpha)$, that is, $\mu\in\Phi(\mu)$.
\end{proof}
To conclude this section, we can prove the uniqueness of the fixed point under the following additional hypotheses
\begin{hypotheses}
    \hypitem[Unique maximizer]{U.1} $A(t,x,\mu,z)$ is a singleton for every $(t,x,\mu,z)$;
    \hypitem[No mean field term in $r$]{U.2} $r=r(t,x,a)$ does not depend on $\mu$;
    \hypitem[Separable running gain]{U.3} $f(t,x,\mu,a)=f_1(t,x,\mu)+f_2(t,x,a)$ for some $f_1,f_2$;
    \hypitem[Monotonicity]{U.4} For every $\mu,\nu \in \mathcal P_1(\mathcal C)$
    \[
    \int_\mathcal{C} \left\{ g(y_T,\mu)-g(y_T,\nu) + \int_0^T [ f_1(t,y_t,\mu)-f_1(t,y_t,\nu) ]dt \right\} (\mu-\nu)(dy) \leq 0,
    \]
    where $y_t = \pi_t(y)$ and $\pi_t:\mathcal{C} \to \real^n$ is the evaluation mapping.
\end{hypotheses}
\begin{theorem}
\label{thm:fixed point uniqueness}
    Assume \hyp{A.1}--\hyp{A.3}, \hyp{A.7}--\hyp{A.12}, \hyp{C}, \hyp{E} and \hyp{U.1}--\hyp{U.4} hold. Then, there exists a unique fixed point for the set-valued map $\mathcal{Q} \ni \mu \to \Phi(\mu) = \phi(\mu,\mathbb{A}(\mu)) \in 2^\mathcal{Q}$.
\end{theorem}
\begin{proof}
    Existence follows from Theorem \ref{thm:existence of fixed point}. As for uniqueness, we follow \cite[Theorem 3.8]{Carmona_Lacker}. By \hyp{U.2}, $\Prob^{\alpha,\mu}$ does not depend on $\mu$, and we denote it by $\Prob^\alpha$. Let $\mu_1,\mu_2\in\mathcal Q$ be two fixed points of $\Phi$. By \hyp{U.1}, $\mathbb A(\mu_i)$ reduces to the process $\alpha^i_t:=\widehat\alpha(t,X_t,\mu_i,Z^{\mu_i}_t)$, so that $\mu_i=\mathscr L_{\Prob^{\alpha^i}}(X)$, $i=1,2$. By \eqref{eq:verification identity}, applied with $\mu=\mu_i$ fixed, for every $\alpha\in\mathcal A$ we have $J^{\mu_i}(\alpha^i)-J^{\mu_i}(\alpha)=\E^\alpha[\int_0^T\Delta^{\alpha,\mu_i}_t\,dt]\geq0$, where $\Delta^{\alpha,\mu_i}\geq0$ is defined as in the proof of Theorem \ref{thm:value function and bsde} with the Hamiltonian $H(\cdot,\cdot,\mu_i,\cdot)$. By \hyp{U.1} and since $\Prob^\alpha\sim\Prob$, this difference vanishes only if $\alpha=\alpha^i$ $dt\otimes\Prob$-a.e. On the other hand, by \hyp{U.3}, for $j=1,2$ we have
    $$
    J^{\mu_1}(\alpha^j)-J^{\mu_2}(\alpha^j)=\E^{\alpha^j}[F(X)]=\int_{\mathcal C}F\,d\mu_j, \qquad F(y):=g(y_T,\mu_1)-g(y_T,\mu_2)+\int_0^T[f_1(t,y_t,\mu_1)-f_1(t,y_t,\mu_2)]dt.
    $$
    Hence, by \hyp{U.4},
    $$
    \big(J^{\mu_1}(\alpha^1)-J^{\mu_1}(\alpha^2)\big)+\big(J^{\mu_2}(\alpha^2)-J^{\mu_2}(\alpha^1)\big)=\int_{\mathcal C}F\,d(\mu_1-\mu_2)\leq0.
    $$
    Since both terms on the left-hand side are nonnegative, they vanish. Therefore $\alpha^1=\alpha^2$ $dt\otimes\Prob$-a.e., and $\mu_1=\mathscr L_{\Prob^{\alpha^1}}(X)=\mathscr L_{\Prob^{\alpha^2}}(X)=\mu_2$.
\end{proof}

\subsection{Approximate Nash equilibria}
\label{subsec:nash equilibria}
In this section, we show how, starting with a solution to the mean field problem, we can suitably provide an approximate Nash equilibrium for the $N$-player game. As explained at the beginning of Section \ref{sec:5}, the equilibrium control cannot be written in closed-loop form in our setting, and we construct the $N$-player game on the reference probability space: the states of the players are independent copies of the uncontrolled SVE, the equilibrium controls are functionals of the players' own noises, and all the controls enter through the Girsanov density, in the spirit of the weak formulation.

Throughout this section, we assume in addition that the maximizer of the Hamiltonian is unique, namely that \hyp{U.1} holds, and we make the following assumptions:
\begin{hypotheses}
    \hypitem[No mean field term in $r$]{F.1} $r=r(t,x,a)$ does not depend on $\mu$;
    \hypitem[Dependence on the marginals]{F.2} For all $(t,x,\mu,a)$, $f(t,x,\mu,a)=f(t,x,\mu_t,a)$, where $\mu_t \in \mathcal P(\real^n)$ denotes the image of $\mu$ under the evaluation map $\pi_t:\mathcal C \to \real^n$;
    \hypitem[Empirical measurability]{F.3} The functions $r,f,g$ are empirically measurable. We recall that a function $w:\mathcal{P}(S) \times E \to F $ is empirically measurable if $(S^n,\mathcal{B}(S^n)) \times (E,\mathcal{B}(E)) \ni ((x_1,\dots,x_n),y) \mapsto w(\frac{1}{n}\sum_{j=1}^n \delta_{x_j},y) \in (F,\mathcal{B}(F))$ is jointly measurable for every $n \geq 1$, where $S$ is a Polish space.
\end{hypotheses}
\noindent Before going further, we need a preliminary definition.

\begin{definition}
\label{def:mfg-solution}
A solution of the MFG is a pair $(\hat{\alpha},\hat\mu) \in \mathcal{A} \times \mathcal{P}_1(\mathcal{C})$ such that:
    \begin{enumerate}
        \item[(i)] \emph{(best response)} $\hat{\alpha}$ maximizes $J^{\hat\mu}$ over $\mathcal{A}$;
        \item[(ii)] \emph{(consistency)} the fixed point condition
        $$
        \mathscr{L}_{\Prob^{\hat\alpha,\hat\mu}}(X) = \hat\mu
        $$
        holds.
    \end{enumerate}
\end{definition}
\noindent Under \hyp{U.1}, a solution of the MFG is provided by the fixed point argument of Section \ref{subsec:5.2}, and every solution has a feedback form in terms of $(X,Z^{\hat\mu})$. Indeed, by \hyp{U.1}, the measurable maximizer $\widehat\alpha$ of Proposition \ref{thm:value function and bsde for MFG} is unique, since $\widehat\alpha(t,x,\mu,z)$ is the only element of $A(t,x,\mu,z)$, and for every $\mu\in\mathcal P_1(\mathcal C)$ the set $\mathbb A(\mu)$ reduces, up to $dt\otimes\Prob$-null sets, to the process $\widehat\alpha(t,X_t,\mu,Z^\mu_t)$. Hence, if $\hat\mu$ is a fixed point given by Theorem \ref{thm:existence of fixed point}, the pair $(\hat\alpha,\hat\mu)$ with $\hat\alpha_t:=\widehat\alpha(t,X_t,\hat\mu,Z^{\hat\mu}_t)$ is a solution of the MFG: $\hat\alpha$ is a best response to $\hat\mu$ by Proposition \ref{thm:value function and bsde for MFG}, and $\hat\mu=\phi(\hat\mu,\hat\alpha)$ is the consistency condition. Conversely, if $(\hat\alpha,\hat\mu)$ is a solution of the MFG, identity \eqref{eq:verification identity}, applied to the control problem with $\mu=\hat\mu$ fixed, together with $J^{\hat\mu}(\hat\alpha)=v^{\hat\mu}_0=Y^{\hat\mu}_0$, gives
$$
\E^{\hat\alpha,\hat\mu}\left[\int_0^T\big(H(t,X_t,\hat\mu,Z^{\hat\mu}_t)-f(t,X_t,\hat\mu,\hat\alpha_t)-Z^{\hat\mu}_t\cdot r(t,X_t,\hat\mu,\hat\alpha_t)\big)dt\right]=Y^{\hat\mu}_0-J^{\hat\mu}(\hat\alpha)=0 .
$$
Since the integrand is nonnegative and $\Prob^{\hat\alpha,\hat\mu}\sim\Prob$, we get $\hat\alpha\in\mathbb A(\hat\mu)$, that is, $\hat\alpha_t=\widehat\alpha(t,X_t,\hat\mu,Z^{\hat\mu}_t)$ $dt\otimes\Prob$-a.e. Without \hyp{U.1}, the fixed point argument only provides some $\alpha\in\mathbb A(\hat\mu)$, which need not be of the form $\widehat\alpha(t,X_t,\hat\mu,Z^{\hat\mu}_t)$ for a given measurable maximizer $\widehat\alpha$; this feedback form is what allows us to transfer the equilibrium control to the players of the $N$-player game below.

\medskip
We start formulating the $N$-player games by fixing a solution $(\hat\alpha,\hat\mu)$ of the MFG, so that $\hat\alpha_t=\widehat\alpha(t,X_t,\hat\mu,Z^{\hat\mu}_t)$ $dt\otimes\Prob$-a.e., where $\widehat\alpha$ is the unique maximizer of the Hamiltonian. Enlarge $(\Omega,\mathcal F,\Prob)$ so as to carry a sequence $(W^1,W^2,\dots)$ of independent $\real^d$-valued Wiener processes and, for each $i\ge1$, let $X^i$ be the solution of the uncontrolled SVE driven by $W^i$
\begin{equation}
\label{eq:N-player states}
    X_t^i = x + \int_0^t K(s,t)\, b(s,X_s^i)\,ds + \int_0^tK(s,t)\,\sigma(s,X_s^i)\,dW_s^i, \quad t\in[0,T].
\end{equation}
Let $(Y^i,Z^i)$ be the solution, in the filtration generated by $W^i$, of Equation \eqref{eq:bsde_MFG} with $\mu=\hat\mu$, forward process $X^i$ and noise $W^i$, namely
\begin{equation}
    -dY_t^i = H(t,X_t^i,\hat\mu,Z_t^i)\,dt - Z_t^i\,dW_t^i, \qquad Y_T^i = g(X_T^i,\hat\mu),
\end{equation}
and define the controls
\begin{equation}
\label{eq:distributed-control}
    \alpha_t^i := \widehat\alpha(t,X_t^i,\hat\mu,Z_t^i), \qquad t\in[0,T].
\end{equation}
Notice that this construction involves no coupling between forward and backward equations: $X^i$ is uncontrolled and $(Y^i,Z^i)$ solves the BSDE of Proposition \ref{thm:value function and bsde for MFG} along $X^i$. By strong uniqueness for \eqref{eq:N-player states} and uniqueness for the BSDE, the processes $(W^i,X^i,Z^i,\alpha^i)$, $i\ge1$, are i.i.d.\ under $\Prob$, each with the same law as $(W,X,Z^{\hat\mu},\hat\alpha)$.

For fixed $N \in \Nat$, let $\mathbb F^N=(\mathcal F^N_t)_{t\in[0,T]}$ be the augmented filtration generated by $(W^1,\dots,W^N)$, let $\mathcal A_N$ be the set of $\mathbb F^N$-progressive $A$-valued processes, and $\mathcal A_N^N$ its $N$-fold product. Notice that $\alpha^i\in\mathcal A_N$ for $i\le N$, since $\alpha^i$ is progressive with respect to the filtration generated by $W^i$. For $\beta=(\beta^1,\dots,\beta^N)\in\mathcal A_N^N$ introduce the probability measure
\begin{equation}
\label{eq:N-player density}
    \frac{d\Prob_N(\beta)}{d\Prob} := \mathcal E\left(\sum_{i=1}^N \int_0^\cdot r(t,X_t^i,\beta_t^i)\,dW_t^i\right)_T.
\end{equation}
By Girsanov's theorem and the boundedness of $r$, the processes $W^{i,\beta}_t:=W^i_t-\int_0^t r(s,X^i_s,\beta^i_s)\,ds$, $i=1,\dots,N$, are independent $\mathbb F^N$-Wiener processes under $\Prob_N(\beta)$, and
$$
X_t^i = x + \int_0^t K(s,t) \big[b(s,X_s^i)+\sigma(s,X^i_s)\,r(s,X^i_s,\beta^i_s)\big]ds + \int_0^tK(s,t)\,\sigma(s,X_s^i)\,dW_s^{i,\beta}, \quad t\in[0,T],
$$
that is, under $\Prob_N(\beta)$ the state of player $i$ is controlled by $\beta^i$. Let $\mu^N:=\frac1N\sum_{j=1}^N\delta_{X^j}$ be the empirical measure of the first $N$ players. Since the processes $X^j$ have continuous paths by Theorem \ref{thm:SVE continuous}, $\mu^N$ is a random probability measure on $\mathcal C$ taking values in $\mathcal P_1(\mathcal C)$ $\Prob$-a.s. , so that $f(t,X^i_t,\mu^N,a)$ and $g(X^i_T,\mu^N)$ are well defined. We define player $i$'s gain functional under $\Prob_N(\beta)$ as
\begin{equation}
\label{eq:N-player gain}
    J_{N,i}(\beta) := \E^{\Prob_N(\beta)}\left[\int_0^T f(t,X_t^i,\mu^N,\beta_t^i)\,dt + g(X_T^i,\mu^N)\right].
\end{equation}
By \hyp{F.2} and \hyp{F.3}, the integrand in the running gain is $\mathbb F^N$-progressive and the terminal gain is $\mathcal F^N_T$-measurable.

The key property of this construction is that, when all players use the controls $\alpha=(\alpha^1,\dots,\alpha^N)$, the players are independent and distributed according to $\hat\mu$. Indeed, since $W^1,\dots,W^N$ are independent, the stochastic exponential in \eqref{eq:N-player density} factorizes as
$$
\frac{d\Prob_N(\alpha)}{d\Prob}=\prod_{i=1}^N\mathcal E\left(\int_0^\cdot r(t,X^i_t,\alpha^i_t)\,dW^i_t\right)_T,
$$
where the $i$-th factor is a functional of $W^i$ only and has $\Prob$-mean one. Hence, under $\Prob_N(\alpha)$, the pairs $(W^i,X^i)$, $i=1,\dots,N$, are independent, and each $X^i$ has law $\mathscr L_{\Prob^{\hat\alpha,\hat\mu}}(X)=\hat\mu$ by the consistency condition in Definition \ref{def:mfg-solution}. We have the following
\begin{theorem}
\label{thm:approx-nash}
Assume \hyp{A.1}--\hyp{A.3}, \hyp{A.7}--\hyp{A.12}, \hyp{E}, \hyp{U.1} and \hyp{F.1}--\hyp{F.3} hold, and let $(\hat\alpha,\hat\mu)$ be a solution of the MFG. Then, the strategies $(\alpha^i)_{i\ge1}$ of \eqref{eq:distributed-control} form an approximate Nash equilibrium: there exists $\eps_N\to0$ such that, for every $N$, $1\le i\le N$ and $\beta^i\in\mathcal A_N$,
$$
J_{N,i}(\alpha^1,\dots,\alpha^{i-1},\beta^i,\alpha^{i+1},\dots,\alpha^N) \le J_{N,i}(\alpha^1,\dots,\alpha^N) + \eps_N.
$$
\end{theorem}

\begin{proof}
We follow \cite[Section 8.1]{Carmona_Lacker}, with $\Prob_N(\alpha)$ in place of their probability measure $P$, and we only detail the points where the argument differs. By symmetry, it suffices to consider player $1$. For $\beta\in\mathcal A_N$, set $\beta^\alpha:=(\beta,\alpha^2,\dots,\alpha^N)\in\mathcal A_N^N$, so that $(\alpha^1)^\alpha=\alpha$, and define the auxiliary gain
$$
J_N'(\beta):=\E^{\Prob_N(\beta^\alpha)}\left[\int_0^T f(t,X^1_t,\hat\mu,\beta_t)\,dt+g(X^1_T,\hat\mu)\right],
$$
in which the empirical measure is replaced by $\hat\mu$.

\smallskip
\noindent\textit{Step 1: $\lim_{N\to\infty}\sup_{\beta\in\mathcal A_N}|J_{N,1}(\beta^\alpha)-J_N'(\beta)|=0$.} This follows from \cite[Lemmas 8.1 and 8.2]{Carmona_Lacker}, whose proofs only use the following properties. First, under $\Prob_N(\alpha)$ the vector $(X^1,\dots,X^N)$ has law $\hat\mu^{\otimes N}$ for every $N$, so that every expectation of a functional of $(X^1,\dots,X^N)$ coincides with the corresponding one in \cite{Carmona_Lacker}. Second, the assumptions (F.4)--(F.5) of \cite{Carmona_Lacker} hold with $\psi=\psi_2$ of Lemma \ref{lemma:topologies on Q}: (F.4) follows from \hyp{E}, since $\tau_{\psi_2}(\mathcal C)$ is finer than the topology induced by $\mathcal W_1$, and (F.5) follows from \hyp{A.11} and Jensen's inequality. Third, since $\beta^\alpha$ and $\alpha$ differ only in the first component,
$$
\frac{d\Prob_N(\beta^\alpha)}{d\Prob_N(\alpha)}=\mathcal E\left(\int_0^\cdot\big[r(t,X^1_t,\beta_t)-r(t,X^1_t,\alpha^1_t)\big]\,dW^{1,\alpha}_t\right)_T,
$$
so that, since $|r(t,X^1_t,\beta_t)-r(t,X^1_t,\alpha^1_t)|\le 2C_r$, arguing as in Remark \ref{rmk:integrability under P^alpha}, these densities are bounded in $L^q(\Prob_N(\alpha))$ for every $q\ge1$, uniformly in $N$ and $\beta\in\mathcal A_N$.

\smallskip
\noindent\textit{Step 2: $J'_N(\beta)\le J'_N(\alpha^1)$ for every $\beta\in\mathcal A_N$.} Fix $\beta\in\mathcal A_N$. Under $\Prob_N(\beta^\alpha)$, the process $W^{1,\beta}_t=W^1_t-\int_0^t r(s,X^1_s,\beta_s)\,ds$ is an $\mathbb F^N$-Wiener process, and the BSDE for $(Y^1,Z^1)$ can be rewritten as
$$
Y^1_0=g(X^1_T,\hat\mu)+\int_0^T f(t,X^1_t,\hat\mu,\beta_t)\,dt+\int_0^T\Delta_t\,dt-\int_0^TZ^1_t\,dW^{1,\beta}_t,
$$
where $\Delta_t:=H(t,X^1_t,\hat\mu,Z^1_t)-f(t,X^1_t,\hat\mu,\beta_t)-Z^1_t\cdot r(t,X^1_t,\beta_t)\ge0$ by definition of $H$. The stochastic integral is a true $\Prob_N(\beta^\alpha)$-martingale: since $Z^1\in\mathbb H^2(\Prob)$ and $d\Prob_N(\beta^\alpha)/d\Prob\in L^2(\Prob)$, the Cauchy--Schwarz inequality gives $\E^{\Prob_N(\beta^\alpha)}\big[(\int_0^T|Z^1_t|^2dt)^{1/2}\big]<\infty$, and the Burkholder--Davis--Gundy inequality applies. Since $Y^1_0$ is deterministic, taking $\Prob_N(\beta^\alpha)$-expectations yields $J'_N(\beta)\le Y^1_0$. For $\beta=\alpha^1$ we have $\Delta\equiv0$, because $\alpha^1_t=\widehat\alpha(t,X^1_t,\hat\mu,Z^1_t)$ maximizes the Hamiltonian, hence $J'_N(\alpha^1)=Y^1_0$.

\smallskip
\noindent We can now conclude. Set $\eps_N:=2\sup_{\beta\in\mathcal A_N}|J_{N,1}(\beta^\alpha)-J_N'(\beta)|$, which tends to zero by Step 1. By Step 2, for every $\beta\in\mathcal A_N$,
$$
J_{N,1}(\beta^\alpha)\le\tfrac12\eps_N+J'_N(\beta)\le\tfrac12\eps_N+J'_N(\alpha^1)\le\eps_N+J_{N,1}(\alpha),
$$
which is the claim for player $1$.
\end{proof}

\begin{remark}
The equilibrium strategies are distributed: by construction, $\alpha^i$ is progressive with respect to the filtration generated by the noise $W^i$ of player $i$ alone, although each player is allowed to deviate using the noises of all the players. However, $\alpha^i$ is not in general a function of the state process $X^i$ alone, since under our assumptions the filtration generated by $X^i$ may be strictly smaller than that generated by $W^i$. This is the case, for instance, for the delayed kernel $G(t)=\mathbf{1}_{\{t\geq\delta\}}$ of Example~\ref{ex:convolution kernels}(iv), which also satisfies \hyp{A.7} with $\theta=1$: for $b\equiv0$ and $\sigma\equiv1$, we have $X^i_t=x+W^i_{(t-\delta)^+}$, so that $X^i_t$ only reveals the noise of player $i$ up to time $t-\delta$, although $\sigma$ is nondegenerate. Whenever the two filtrations coincide, $\alpha^i$ is a closed-loop function of player $i$'s own state.
\end{remark}

\noindent Theorem \ref{thm:approx-nash} does not provide an explicit rate of convergence for $\eps_N$. Indeed, $\eps_N$ is determined by the error made by replacing the empirical measure $\mu^N$ with $\hat\mu$ in the gains $f$ and $g$, and Assumption \hyp{E} only requires these maps to be continuous in the measure argument, so that this error may converge to zero arbitrarily slowly. An explicit rate can be obtained under a quantitative dependence on the measure. We consider here interactions through a moment of the marginals of the population.
\begin{hypotheses}
        \hypitem[Lipschitz dependence through a moment]{L} There exist a measurable function $\zeta:\real^n\to\real^\ell$ and constants $C_\zeta,L_\zeta>0$ such that $|\zeta(x)|\leq C_\zeta(1+|x|)$ for every $x\in\real^n$ and
    \[
        \begin{aligned}
            |f(t,x,\mu,a)-f(t,x,\nu,a)| & \leq L_\zeta(1+|x|)\Big|\int_{\mathcal C}\zeta(y_t)\,(\mu-\nu)(dy)\Big|, \\
            |g(x,\mu)-g(x,\nu)| & \leq L_\zeta(1+|x|)\Big|\int_{\mathcal C}\zeta(y_T)\,(\mu-\nu)(dy)\Big|.
        \end{aligned}
    \]
\end{hypotheses}
\begin{proposition}
\label{prop:rate nash}
    Under the assumptions of Theorem \ref{thm:approx-nash}, assume in addition that \hyp{L} holds. Then, there exists a constant $C>0$, independent of $N$, such that, for every $N$, $1\le i\le N$ and $\beta^i\in\mathcal A_N$,
    $$
    J_{N,i}(\alpha^1,\dots,\alpha^{i-1},\beta^i,\alpha^{i+1},\dots,\alpha^N) \le J_{N,i}(\alpha^1,\dots,\alpha^N) + \frac{C}{\sqrt N}.
    $$
\end{proposition}
\begin{proof}
    By symmetry, we consider player $1$, and we use the notation of the proof of Theorem \ref{thm:approx-nash}. By the last part of that proof, $\eps_N=2\sup_{\beta\in\mathcal A_N}|J_{N,1}(\beta^\alpha)-J'_N(\beta)|$, so that it suffices to show that $|J_{N,1}(\beta^\alpha)-J'_N(\beta)|\leq C/\sqrt N$ for every $\beta\in\mathcal A_N$, with $C$ independent of $N$ and $\beta$. Fix $\beta\in\mathcal A_N$. By definition of $J_{N,1}$ and $J'_N$, we have
    $$
    J_{N,1}(\beta^\alpha)-J'_N(\beta)=\E^{\Prob_N(\beta^\alpha)}\left[\int_0^T\big(f(t,X^1_t,\mu^N,\beta_t)-f(t,X^1_t,\hat\mu,\beta_t)\big)dt+g(X^1_T,\mu^N)-g(X^1_T,\hat\mu)\right].
    $$
    For $t\in[0,T]$, we set
    $$
    D^N_t:=\int_{\mathcal C}\zeta(y_t)\,(\mu^N-\hat\mu)(dy)=\frac1N\sum_{j=1}^N\zeta(X^j_t)-\int_{\mathcal C}\zeta(y_t)\,\hat\mu(dy).
    $$
    Applying \hyp{L}, we obtain
    \begin{equation}
    \label{eq:rate bound}
        |J_{N,1}(\beta^\alpha)-J'_N(\beta)|\leq L_\zeta\int_0^T\E^{\Prob_N(\beta^\alpha)}\big[(1+|X^1_t|)|D^N_t|\big]dt+L_\zeta\,\E^{\Prob_N(\beta^\alpha)}\big[(1+|X^1_T|)|D^N_T|\big].
    \end{equation}
    Under $\Prob_N(\beta^\alpha)$, the states $X^1,\dots,X^N$ are in general neither independent nor identically distributed. On the other hand, under $\Prob_N(\alpha)$ they are i.i.d.\ with law $\hat\mu$, as shown above. Hence, as in the proof of \cite[Proposition 6.1]{Carmona_Lacker}, we change measure and, by H\"older's inequality with exponents $2$, $4$ and $4$, for every $t\in[0,T]$ we get
    $$
    \E^{\Prob_N(\beta^\alpha)}\big[(1+|X^1_t|)|D^N_t|\big]\leq\E^{\Prob_N(\alpha)}\Big[\Big(\frac{d\Prob_N(\beta^\alpha)}{d\Prob_N(\alpha)}\Big)^2\Big]^{\frac12}\,\E^{\Prob_N(\alpha)}\big[(1+|X^1_t|)^4\big]^{\frac14}\,\E^{\Prob_N(\alpha)}\big[|D^N_t|^4\big]^{\frac14}.
    $$
    We estimate the three factors separately, denoting by $C$ a constant independent of $N$, $t$ and $\beta$, which may change from line to line. As observed in the proof of Theorem \ref{thm:approx-nash}, the density $d\Prob_N(\beta^\alpha)/d\Prob_N(\alpha)$ is bounded in $L^2(\Prob_N(\alpha))$ uniformly in $N$ and $\beta\in\mathcal A_N$, so that the first factor is bounded by $C$. As for the second one, since $X^1$ has law $\hat\mu$ under $\Prob_N(\alpha)$, we have
    $$
    \E^{\Prob_N(\alpha)}\big[(1+|X^1_t|)^4\big]\leq C\Big(1+\int_{\mathcal C}\|y\|_\infty^4\,\hat\mu(dy)\Big)\leq C,
    $$
    where the integral is finite by Lemma \ref{lemma:topologies on Q}(i) with $p=4$, since $\hat\mu=\phi(\hat\mu,\hat\alpha)\in\mathcal Q$ by Remark \ref{rmk:constant M}. As for the third factor, since each $X^j_t$ has law $\hat\mu_t$ under $\Prob_N(\alpha)$, we have $\int_{\mathcal C}\zeta(y_t)\,\hat\mu(dy)=\E^{\Prob_N(\alpha)}[\zeta(X^j_t)]$, so that
    $$
    D^N_t=\frac1N\sum_{j=1}^N\Big(\zeta(X^j_t)-\E^{\Prob_N(\alpha)}[\zeta(X^j_t)]\Big)
    $$
    is the normalized sum of $N$ independent centered random vectors in $\real^\ell$. Hence, by the Marcinkiewicz--Zygmund inequality, applied componentwise, by the inequality $\big(\sum_{j=1}^Na_j\big)^2\leq N\sum_{j=1}^Na_j^2$ and since $X^1,\dots,X^N$ are identically distributed under $\Prob_N(\alpha)$, we get
    $$
    \E^{\Prob_N(\alpha)}\big[|D^N_t|^4\big]\leq\frac{C}{N^4}\,\E^{\Prob_N(\alpha)}\Big[\Big(\sum_{j=1}^N\big|\zeta(X^j_t)-\E^{\Prob_N(\alpha)}[\zeta(X^j_t)]\big|^2\Big)^2\Big]\leq\frac{C}{N^2}\,\E^{\Prob_N(\alpha)}\Big[\big|\zeta(X^1_t)-\E^{\Prob_N(\alpha)}[\zeta(X^1_t)]\big|^4\Big].
    $$
    Finally, by Jensen's inequality, the growth of $\zeta$ in \hyp{L} and the estimate of the second factor,
    $$
    \E^{\Prob_N(\alpha)}\Big[\big|\zeta(X^1_t)-\E^{\Prob_N(\alpha)}[\zeta(X^1_t)]\big|^4\Big]\leq C\,\E^{\Prob_N(\alpha)}\big[|\zeta(X^1_t)|^4\big]\leq C\,\E^{\Prob_N(\alpha)}\big[(1+|X^1_t|)^4\big]\leq C,
    $$
    so that $\E^{\Prob_N(\alpha)}[|D^N_t|^4]\leq C/N^2$. Combining the estimates of the three factors, we conclude that $\E^{\Prob_N(\beta^\alpha)}[(1+|X^1_t|)|D^N_t|]\leq C/\sqrt N$ for every $t\in[0,T]$, and \eqref{eq:rate bound} gives $|J_{N,1}(\beta^\alpha)-J'_N(\beta)|\leq C/\sqrt N$.
\end{proof}

\section{MFG extension of the advertising model}
\label{sec:6}
In Section \ref{sec:3}, we treated the advertising decision of a single firm in isolation, with its goodwill evolving in response only to its own investment and to idiosyncratic demand noise. This is, of course, a simplification as firms always compete with others for advertising. A firm's ability to capture and retain customer attention is a relative rather than an absolute quantity since consumer attention is contested by all competitors simultaneously, so that the profitability of a given advertising expenditure depends not only on a firm's own goodwill but on how it compares with that of its rivals.

Casting a memory-dependent advertising model as a mean field problem is not itself new, and two recent papers are directly relevant here. Gozzi, Masiero and Rosestolato \cite{Gozzi_Masiero_Rosestolato_advertising} study a carryover-effect advertising model with mean field terms from the perspective of a planner maximizing the industry's average profit, which is a mean field control problem, in which a single decision maker chooses the advertising policy of the whole population of firms. Closer to the philosophy we carry out below, Ricciardi and Rosestolato \cite{Ricciardi_Rosestolato_advertising} consider a genuinely competitive version of the problem, with a delay-type carryover effect, cast as a mean field game on a lifted infinite-dimensional space, and obtain an explicit solution after specializing to a simpler case. In that case, the mean field terms enter additively, so that the mean field game system decouples and the optimal advertising policy does not depend on the population. In the model below, instead, the average goodwill of the market acts multiplicatively on the firm's own goodwill, so that the best response depends genuinely on the distribution of the competitors.

As the number of firms tends to infinity the
problem reduces to the mean field game framework of
Section \ref{sec:5}. In this limit, the representative firm
takes as given a distribution $\mu \in \mathcal{P}_1(\C)$ for the
population, where $\C = C([0,T]; \real)$, and computes the best response by solving the optimal control problem for that particular $\mu$. In other words, the starting point is the same model as in Section \ref{sec:3}
$$
X_t = x + \int_0^t G(t-s)[-\beta X_s + \eta X_s u_s]ds + \sigma\int_0^t G(t-s)X_sdW_s^u.
$$
For a fixed $\mu \in \mathcal{P}_1(\C)$, we consider a gain functional in which the profitability of the firm's goodwill depends on the average goodwill of all the other firms, namely
\begin{equation}
  \label{eq:gain_MFG}
  J^\mu(u) = \E^{u}\!\left[
    \int_0^T \Bigl[\bigl(\gamma - c_1 \, m(\mu, s)\bigr)^+ X_s - \delta u_s^2\Bigr] \, ds
    + \bigl(\lambda - c_2 \, m(\mu, T)\bigr)^+ X_T
  \right],
\end{equation}
where
\begin{equation}
  \label{eq:mean_field_term}
  m(\mu, t) := \int_{\C} \pi_t(y) \, \mu(dy), \qquad \mu\in\mathcal P_1(\C),\ t \in [0,T],
\end{equation}
is the average goodwill of the population at time $t \in [0,T]$, $c_1, c_2 \geq 0$ parametrise the competitive pressure exerted by the market. The quantities $(\gamma - c_1 m(\mu,t))^+$ and $(\lambda - c_2 m(\mu,T))^+$ are the instantaneous and terminal profit rates per unit of goodwill, and they are nonincreasing with respect to the average goodwill of the market: the larger the goodwill accumulated by the competitors, the less a unit of the firm's own goodwill is worth, since consumer attention is shared among more established products. When $c_1=c_2=0$ we recover the model of Section \ref{sec:3}, while the instantaneous (resp.\ terminal) profit rate vanishes as soon as $c_1m(\mu,t)\geq\gamma$ (resp.\ $c_2m(\mu,T)\geq\lambda$): in this case, the market is saturated and an additional unit of goodwill is no longer profitable. To ease the notation, for $\mu \in \mathcal P_1(\C)$ we set
$$
\gamma_\mu(t) := \bigl(\gamma - c_1\, m(\mu,t)\bigr)^+, \quad t \in [0,T], \qquad \lambda_\mu := \bigl(\lambda - c_2\, m(\mu,T)\bigr)^+,
$$
so that, for fixed $\mu$, the gain functional \eqref{eq:gain_MFG} is that of Section \ref{sec:3} with the constant profit rates $\gamma$ and $\lambda$ replaced by the deterministic rates $\gamma_\mu(\cdot)$ and $\lambda_\mu$. In the notation of Section \ref{sec:5}, we have
$$
b(x) = -\beta x, \quad \sigma(x) = \sigma x, \quad r(a) = \frac{\eta}{\sigma}a, \quad f(t,x,\mu,a) = \gamma_\mu(t)\,x - \delta a^2, \quad g(x,\mu) = \lambda_\mu\, x,
$$
with $A=[0,M]$ as in Section \ref{sec:3}.

As in Section \ref{sec:3}, we assume \hyp{CM}, which implies \hyp{A.3}, \hyp{A.7} and the nonnegativity of the goodwill (see Proposition \ref{prop:nonnegativity goodwill} and its proof). The model then fits into the framework of Section \ref{sec:5}, as the following lemma shows.

\begin{lemma}
\label{lemma:advertising assumptions}
The competitive advertising model satisfies all the assumptions of Proposition \ref{thm:value function and bsde for MFG} and Theorems \ref{thm:existence of fixed point}, \ref{thm:fixed point uniqueness} and \ref{thm:approx-nash}.
\end{lemma}
\begin{proof}
\textit{Assumptions \hyp{A.1}--\hyp{A.2}, \hyp{A.8}--\hyp{A.12}.} Assumptions \hyp{A.1}--\hyp{A.2} hold as in Section \ref{sec:3}, while \hyp{A.8}--\hyp{A.10} and \hyp{A.12} hold since $A=[0,M]$ is compact and convex, $r(a)=\frac{\eta}{\sigma}a$ is bounded, continuous, and $a \mapsto f(t,x,\mu,a)=\gamma_\mu(t)x-\delta a^2$ is continuous. Since $|\pi_t(y)|\le\|y\|_\infty$, we have $|m(\mu,t)|\le\int_{\C}\|y\|_\infty\,\mu(dy)$ for every $t\in[0,T]$, hence
$$
|f(t,x,\mu,a)|+|g(x,\mu)| \le \Big(\gamma+\lambda+(c_1+c_2)\int_{\C}\|y\|_\infty\,\mu(dy)\Big)|x| + \delta M^2,
$$
and \hyp{A.11} holds for a suitable constant $C_{f,g}$.

\smallskip
\noindent\textit{Assumption \hyp{E}.} Let $\mu,\nu\in\mathcal P_1(\C)$ and $t\in[0,T]$. For every $\kappa\in\Pi(\mu,\nu)$, we have
$$
|m(\mu,t)-m(\nu,t)| = \left| \int_{\C\times\C} (y_t-y'_t)\, \kappa(dy,dy') \right| \leq  \int_{\C\times\C} \|y-y'\|_\infty\, \kappa(dy,dy'),
$$
and taking the infimum over $\kappa\in\Pi(\mu,\nu)$ gives $|m(\mu,t)-m(\nu,t)|\le\mathcal W_1(\mu,\nu)$. Since $z\mapsto z^+$ is Lipschitz, we get $|f(t,x,\mu,a_1)-f(t,x,\nu,a_2)|\le c_1|x|\,\mathcal W_1(\mu,\nu)+\delta|a^2_1-a^2_2|$ and $|g(x,\mu)-g(x,\nu)|\le c_2|x|\,\mathcal W_1(\mu,\nu)$, while $(\mu,a)\mapsto r(a)$ is continuous, since $r$ does not depend on $\mu$. This gives \hyp{E}.

\smallskip
\noindent\textit{Assumptions \hyp{C} and \hyp{U.1}--\hyp{U.4}.} For every $(t,x,\mu,z)$, the map $a\mapsto \gamma_\mu(t)\,x-\delta a^2+z\frac{\eta}{\sigma}a$ is strictly concave on $[0,M]$, hence $A(t,x,\mu,z)$ is a singleton, and both \hyp{C} and \hyp{U.1} hold. Assumption \hyp{U.2} is clear, and \hyp{U.3} holds with $f_1(t,x,\mu)=\gamma_\mu(t)\,x$ and $f_2(t,x,a)=-\delta a^2$. Finally, for every $\mu,\nu\in\mathcal P_1(\C)$ we have
$$
g(y_T,\mu)-g(y_T,\nu)=\big(\lambda_\mu-\lambda_\nu\big)y_T,\qquad f_1(t,y_t,\mu)-f_1(t,y_t,\nu)=\big(\gamma_\mu(t)-\gamma_\nu(t)\big)y_t,
$$
and, since $\int_{\C}y_t\,(\mu-\nu)(dy)=m(\mu,t)-m(\nu,t)$, the integral in \hyp{U.4} equals
$$
\big(\lambda_\mu-\lambda_\nu\big)\big(m(\mu,T)-m(\nu,T)\big)+\int_0^T\big(\gamma_\mu(t)-\gamma_\nu(t)\big)\big(m(\mu,t)-m(\nu,t)\big)dt\le 0,
$$
where each term is nonpositive since $[(\gamma-c_1z_1)^+-(\gamma-c_1z_2)^+](z_1-z_2)\leq 0$ and $[(\lambda-c_2z_1)^+-(\lambda-c_2z_2)^+](z_1-z_2)\leq 0$  for every $z_1,z_2 \in \real$ because the maps $z\mapsto(\gamma-c_1z)^+$ and $z\mapsto(\lambda-c_2z)^+$ are nonincreasing.

\smallskip
\noindent\textit{Assumptions \hyp{F.1}--\hyp{F.3}.} Assumption \hyp{F.1} coincides with \hyp{U.2}, and \hyp{F.2} holds since $f$ depends on $\mu$ only through its time-$t$ marginal, via $m(\mu,t)$. As for \hyp{F.3}, for every $N$ the map $(y^1,\dots,y^N,t,x,a)\mapsto f\big(t,x,\frac1N\sum_{j=1}^N\delta_{y^j},a\big)=\big(\gamma-\frac{c_1}{N}\sum_{j=1}^N y^j_t\big)^+x-\delta a^2$ is jointly continuous, hence jointly measurable, and similarly for $g$.
\end{proof}

Since the function $r$ does not depend on $\mu$, the change of probability for the dynamics of the SVE only depends on the control process $u$, and the Hamiltonian reads
$$
H(t,x,\mu,z) = \sup_{a \in [0,M]} \left\{ \gamma_\mu(t)\,x - \delta a^2 + z \frac{\eta}{\sigma}a \right\}, \quad t\in[0,T],\ x \in \real,\ \mu\in\mathcal P_1(\C),\ z \in \real.
$$
As in Section \ref{sec:3}, the supremum can be computed explicitly, namely
\begin{equation}
\label{eq:hamiltonian_adv_MFG}
    H(t,x,\mu,z) = \begin{dcases}
        \gamma_\mu(t)\,x, & z \leq 0 \\
        \gamma_\mu(t)\,x + \frac{\eta^2}{4\delta\sigma^2}z^2, & 0 < z \leq 2\frac{M\delta \sigma}{\eta} \\[0.2cm]
        \gamma_\mu(t)\,x + \frac{\eta}{\sigma}Mz-\delta M^2, & z > 2\frac{M\delta \sigma}{\eta}
    \end{dcases}
\end{equation}
and the maximizer is again the map $\widehat{u}(z)$ given by \eqref{eq:hat u in advertising}, which does not depend on $(t,x,\mu)$. Thus, we can find an optimal control by solving the following BSDE
\begin{equation}
\label{eq:bsde_adv_MFG}
    \begin{dcases}
        -dY^\mu_t = H(t,X_t,\mu,Z_t^\mu)dt - Z_t^\mu dW_t, \quad t \in [0,T] \\
        Y_T^\mu = \lambda_\mu X_T
    \end{dcases}
\end{equation}
and defining $\widehat{u}^\mu_t = \widehat{u}(Z_t^\mu)$: by Proposition \ref{thm:value function and bsde for MFG}, $\widehat u^\mu$ is an optimal control for $J^\mu$, namely for the optimization problem with $\mu$ fixed. Notice that, although the map $\widehat u$ is the same as in the single-firm problem, the best response $\widehat u^\mu$ depends on $\mu$ through the process $Z^\mu$, since the driver and the terminal condition of \eqref{eq:bsde_adv_MFG} involve the profit rates $\gamma_\mu(\cdot)$ and $\lambda_\mu$. In particular, the best response depends on the population only through the deterministic curve $t \mapsto m(\mu,t)$.

The next step is to find a fixed point, namely to find $\hat\mu \in \mathcal{P}_1(\C)$ such that $\hat\mu = \mathscr{L}_{\Prob^{\hat u}}(X)$, where $\hat u_t = \widehat u(Z^{\hat \mu}_t)$ and
$$
\begin{aligned}
        L^{\hat u}_t & = \exp\left\{ \int_0^t \frac{\eta}{\sigma}\hat u_sdW_s - \frac{1}{2}\int_0^t \left|\frac{\eta}{\sigma}\hat u_s\right|^2ds \right\} \\[0.02cm]
    {\rm{d}}\Prob^{\hat u} & = L_T^{\hat u}\, \rm{d}\Prob.
    \end{aligned}
$$
By Lemma \ref{lemma:advertising assumptions}, Theorems \ref{thm:existence of fixed point} and \ref{thm:fixed point uniqueness} apply: there exists a unique fixed point $\hat\mu$ and, by the discussion in Section \ref{subsec:nash equilibria}, the pair $(\hat u,\hat\mu)$ is a solution of the MFG. From an economic point of view, uniqueness rests on the monotonicity condition \hyp{U.4}, which holds because the marginal profitability of every firm's own goodwill is a nonincreasing function of the average goodwill of the market.

\smallskip
We now turn to the game with $N$ firms, following the construction of Section \ref{subsec:nash equilibria}. Let $(W^1,W^2,\dots)$ be a sequence of independent real Wiener processes and, for each $i\ge1$, let $X^i$ be the goodwill of firm $i$ in the absence of advertising, namely the solution of
\begin{equation}
    X_t^i = x - \beta\int_0^t G(t-s)X^i_s\,ds + \sigma\int_0^t G(t-s)X^i_s\,dW_s^i, \quad t\in[0,T].
\end{equation}
Let $(Y^i,Z^i)$ be the solution, in the filtration generated by $W^i$, of Equation \eqref{eq:bsde_adv_MFG} with $\mu=\hat\mu$, forward process $X^i$ and noise $W^i$, namely
\begin{equation}
    -dY_t^i = H(t,X_t^i,\hat\mu,Z_t^i)\,dt - Z_t^i\,dW_t^i, \qquad Y_T^i = \lambda_{\hat\mu} X_T^i,
\end{equation}
and define the advertising strategies
\begin{equation}
\label{eq:definition of optimal controls in advertising for nash}
    u_t^i := \widehat u(Z_t^i), \qquad t\in[0,T].
\end{equation}
Each firm thus invests according to a functional of its own demand noise only. For fixed $N$, let $\mathbb F^N$ be the augmented filtration generated by $(W^1,\dots,W^N)$ and $\mathcal A_N$ the set of $\mathbb F^N$-progressive $[0,M]$-valued processes, as in Section \ref{subsec:nash equilibria}. For $v=(v^1,\dots,v^N)\in\mathcal A_N^N$ introduce the probability measure
\begin{equation*}
    \frac{d\Prob_N(v)}{d\Prob} := \mathcal E\left(\sum_{i=1}^N \int_0^\cdot \frac{\eta}{\sigma}\,v^i_t\,dW_t^i\right)_T.
\end{equation*}
By Girsanov's theorem, under $\Prob_N(v)$ the processes $W^{i,v}_t:=W^i_t-\frac{\eta}{\sigma}\int_0^t v^i_s\,ds$, $i=1,\dots,N$, are independent $\mathbb F^N$-Wiener processes, and
$$
X^i_t = x+\int_0^t G(t-s)\big[-\beta X^i_s+\eta X^i_s v^i_s\big]ds+\sigma\int_0^t G(t-s)X^i_s\,dW^{i,v}_s, \quad t\in[0,T],
$$
that is, under $\Prob_N(v)$ firm $i$ invests in advertising according to $v^i$. Notice that a deviating firm may base its investment on the demand noises of all its competitors, whereas the strategies \eqref{eq:definition of optimal controls in advertising for nash} only use each firm's own noise. As shown in Section \ref{subsec:nash equilibria}, when all firms use these strategies, i.e.\ under $\Prob_N(u)$ with $u=(u^1,\dots,u^N)$, the goodwill processes $X^1,\dots,X^N$ are i.i.d.\ with law $\hat\mu$. Let $\mu^N:=\frac1N\sum_{j=1}^N\delta_{X^j}$ be the  empirical measure of the first $N$ firms, which takes values in $\mathcal P_1(\C)$ $\Prob$-a.s.\ (notice that $m(\mu^N,t)=\frac{1}{N}\sum_{j=1}^N X^j_t$), and define firm $i$'s gain functional under $\Prob_N(v)$ as
\begin{equation}
    J_{N,i}(v) := \E^{\Prob_N(v)}\left[\int_0^T \left\{ \Big(\gamma - \frac{c_1}{N}\sum_{j=1}^N X^j_t\Big)^+X^i_t - \delta (v^i_t)^2 \right\}dt + \Big(\lambda - \frac{c_2}{N}\sum_{j=1}^N X^j_T\Big)^+X^i_T \right].
\end{equation}
The model also satisfies \hyp{L} with $\zeta(x)=x$ and $L_\zeta=\max\{c_1,c_2\}$. Indeed, we have $|f(t,x,\mu,a)-f(t,x,\nu,a)|=|\gamma_\mu(t)-\gamma_\nu(t)||x|\leq c_1|m(\mu,t)-m(\nu,t)||x|$, and similarly $|g(x,\mu)-g(x,\nu)|\leq c_2|m(\mu,T)-m(\nu,T)||x|$. Hence, by Lemma \ref{lemma:advertising assumptions}, Theorem \ref{thm:approx-nash} and Proposition \ref{prop:rate nash} apply and yield the following.
\begin{proposition}
The strategies $(u^i)_{i\ge1}$ of \eqref{eq:definition of optimal controls in advertising for nash} form an approximate Nash equilibrium: there exists a constant $C>0$, independent of $N$, such that, for every $N$, $1\le i\le N$ and $v^i\in\mathcal A_N$,
$$
J_{N,i}(u^1,\dots,u^{i-1},v^i,u^{i+1},\dots,u^N) \le J_{N,i}(u^1,\dots,u^N) + \frac{C}{\sqrt N}.
$$
\end{proposition}

\bigskip

\noindent\textbf{Acknowledgements.} The author wishes to sincerely thank Mattia Martini for the valuable collaboration on the mean field games section.

\bibliography{bibliography.bib}
\bibliographystyle{plain}

\end{document}